\documentclass[amsfonts,12pt]{amsart}

\makeatletter
\@namedef{subjclassname@2020}{\textup{2020} Mathematics Subject Classification}
\makeatother

\usepackage{url}

\usepackage{amssymb}
\usepackage{color}
\usepackage{pifont}

\usepackage{epsfig}

\newcommand{\ee}{\varepsilon}

\newcommand{\E}{{\mathbb E}}
\newcommand{\N}{{\mathbb N}}

\newcommand{\R}{{\mathbb R}}

\newcommand{\cH}{{\mathcal H}}

\newcommand{\cK}{\mathcal K}

\newtheorem{thm}{Theorem}[section]

\newtheorem{lem}[thm]{Lemma}
\newtheorem{cor}[thm]{Corollary}
\newtheorem{rem}[thm]{Remark}
\newtheorem{prop}[thm]{Proposition}

\newtheorem{prob}[thm]{Problem}

\newcommand{\bd}{{\partial}}
\newcommand{\inte}{{\mathrm{int}}\,}
\newcommand{\relint}{{\mathrm{relint}}\,}
\newcommand{\cl}{{\mathrm{cl}}\,}
\newcommand{\conv}{{\mathrm{conv}}\,}

\newcommand{\sph}{S^{n-1}}
\newcommand{\D}{\Delta_{S}}
\newcommand{\grad}{\nabla}
\newcommand{\Hess}{\nabla^2}
\newcommand{\dive}{{\mathrm{div}}}

\newcommand{\tr}{{\mathrm{tr}}}
\newcommand{\av}{{\mathrm{Av}}}

\begin{document}

\hfill\today
\medskip

\title{Shadow systems and $L^p$-centroid bodies}
\author[Richard J. Gardner]{Richard J. Gardner}
\address{Department of Mathematics, Western Washington University,
Bellingham, WA 98225-9063, USA} \email{Richard.Gardner@wwu.edu}
\subjclass[2020]{Primary: 52A20, 52A40; secondary: 52A22, 52A38, 60D05} \keywords{shadow system, $L^p$-centroid body, Rogers--Shephard inequality, $M$-addition, $L^p$-Busemann--Petty centroid inequality, Banach function space, rearrangement-invariant}
\dedicatory{In memory of Paolo Gronchi}
\maketitle
	
\begin{abstract}
In 2000, Lutwak, Yang, and Zhang proved the $L^p$-Busemann--Petty centroid inequality. Campi and Gronchi re-proved it in 2002 by showing that the $L^p$-centroid bodies associated with a parallel chord movement (a special type of shadow system) form a shadow system. Their approach and an alternative one hinted at by Gronchi in 2023 are examined. Contributions are made to the theory of shadow systems, Gronchi's alternative method is brought to fruition, and a new short proof of the Campi--Gronchi result is obtained. Examples show that its parallel chord movement assumption cannot be weakened and that the volume of the $L^p$-centroid bodies in a general shadow system need not be convex in the shadow system parameter. A sharp Rogers--Shephard inequality for $M$-addition, with its equality condition, is established, encompassing the classical, $L^p$, Orlicz, and
Orlicz--Lorentz versions. A general sharp law-invariant Busemann--Petty centroid inequality is established, together with its equality condition under an additional norm hypothesis, via
a generalization of the Campi--Gronchi result to Banach function spaces. A random simplex formula for the volume of an $L^p$-centroid body, proved by Petty for $p=1$ and by Blaschke for $p=2$, is shown to hold universally only for these exponents. The corresponding measure version for $L^p$ zonoids is likewise shown to hold universally only for these exponents, completing
a related investigation of Gordon and Junge.
\end{abstract}

\section{Introduction}

The {\em centroid body} $\Gamma K$ of a compact set $K$ of positive volume in $\R^n$ is a fundamental object in geometry whose origins can be traced back to Dupin and which appears in the work of Blaschke; see \cite[Note~9.1]{Gar06} and \cite[Section~10.8]{S}.  If $K$ is origin-symmetric, the boundary of $\Gamma K$ is the locus of centroids of halves of $K$ in $\R^n$ formed by slicing $K$ by hyperplanes through the origin. When $K$ is a convex body, Petty \cite[(3.18), p.~1544]{Pet} proved a sharp lower bound for the volume $V(\Gamma K)$ in terms of $V(K)$, now called the Busemann--Petty centroid inequality; centroid bodies are linearly covariant, i.e., $\Gamma(\phi K)=\phi(\Gamma K)$ when $\phi$ is a nonsingular linear transformation.  This affine isoperimetric inequality, and others related to it, are far stronger than classical isoperimetric inequalities; see \cite[Chapter~9]{Gar06}.

In the course of developing the $L^p$-Brunn--Minkowski theory \cite[Note~9.5]{Gar06}, \cite[Section~9.1]{S}, a far-reaching extension of the classical Brunn--Minkowski theory,
Lutwak and Zhang \cite{LZ} introduced the {\em $L^p$-centroid body} $\Gamma_pK$, $p\ge 1$ (see \eqref{pcentroid} below, where $\Gamma_1 K=\Gamma K$), for which Lutwak, Yang, and Zhang \cite{LYZ2} established the inequality corresponding to Petty's result.  Their {\em $L^p$-Busemann-Petty centroid inequality} states that
\begin{equation}\label{LPC}
\frac{V(\Gamma_pK)}{V(K)}\ge \frac{V(\Gamma_pB^n)}{V(B^n)},
\end{equation}
where $p\ge 1$ and $K$ is a convex body in $\R^n$, and where equality holds if and only if $K$ is an origin-symmetric ellipsoid. It is one of the most powerful known affine inequalities, implying for example both the $L^p$-Petty projection inequality and the Blaschke--Santal\'o inequality for centrally symmetric convex bodies. As a hint to the very extensive literature around the inequality and its extensions, we refer the reader to \cite[(10.75), p.~568]{S} and \cite{BS, Hab, HS, HJS, HLPRY1, HLPRY2, Lv, LZS, Ngu, PP12, Zha}.

$L^p$-centroid bodies are prominent in the extensive theory around Bourgain's slicing problem \cite[Problem~8.3]{Gupdate} and play a central role in Paouris's celebrated work \cite{Pao06} on concentration of measure for log-concave distributions, but their importance extends well beyond convex geometry. In particular, \eqref{LPC} has been used to establish sharp affine Sobolev, logarithmic Sobolev, and Gagliardo--Nirenberg inequalities, as well as the affine P\'olya--Szeg\H{o} principle \cite{HJM16, HJM19, Ngu16}. These developments have in turn led to applications in nonlinear partial differential equations and spectral theory \cite{HJM21}.  The $L^p$-centroid bodies are also closely connected with moment-entropy inequalities in information theory \cite{LLYZ}. The classical centroid body has even found algorithmic applications in machine learning, in independent component analysis for heavy-tailed distributions \cite{AGNR}.

In their influential paper \cite{CG}, Campi and Gronchi found a new approach to \eqref{LPC} via the following result.

\begin{prop}\label{prop1}
{\em (Campi and Gronchi \cite[Theorem~2.1]{CG}.)} If $(K_t)_{t\in I}$ is a parallel chord movement of convex bodies in $\R^n$ along a direction $v$ and $p\ge 1$, then $(\Gamma_p(K_t))_{t\in I}$ is also a shadow system along $v$.
\end{prop}

Shadow systems are families of compact convex sets in $\R^n$, the convex hulls of collections of points moving in a fixed direction $v$, each point with its own constant speed. Each set in the system is the oblique projection onto $\R^n$ of a single auxiliary compact convex set in $\R^{n+1}$.  A parallel chord movement is a special shadow system in which points in chords parallel to $v$ all move with the same speed and the convex hull operation has no effect. See Section~\ref{preliminaries} for precise definitions and basic terminology.  From Proposition~\ref{prop1}, Campi and Gronchi needed only a few lines in \cite[p.~134]{CG}, using the result of Rogers and Shephard \cite[Lemma~1]{RS} that if $(K_t)$ is a shadow system, then $V(K_t)$ is a convex function of $t$, to provide a new proof of \eqref{LPC}.

Application of shadow systems began, via the very closely related linear parameter systems, when Rogers and Shephard \cite{RS} revisited their celebrated inequality, first established the year before in \cite{RS2}.  The method has been taken up by many authors (see, for example, \cite{AF, CG4, CG5, CY, CLXX, CFPP, Kip, LW, LX, MR, MU, PP17, PPT, PRB, Sar, ZF}, as well as others cited in the text below; the list is far from complete).  The spectacular recent work of Chen, Li, Xi, and Xu \cite{CLXX} deserves special mention. The authors introduce the concept of an admissible shadow system, and use it to give a complete proof of the infamous Mahler conjecture in three dimensions. Two papers generated by OpenAI, dated September~22, 2026, claim a solution of the conjecture in $n$ dimensions via a different method, but we are of the opinion that the technique in \cite{CLXX} should extend and provide a more natural proof.  In any case, it is clear that the method of shadow systems still has much to offer.

Our investigation was prompted by a very brief remark by Gronchi in \cite[pp.~261--262]{BG}, hinting at a shorter proof of Proposition~\ref{prop1}. In the course of attempting to understand this remark, we were led to undertake a thorough investigation of Proposition~\ref{prop1}, as well as the various types of shadow systems in the literature.  Our first result, Proposition~\ref{propshadow}, clarifies the relation between shadow systems and standard shadow systems defined by \eqref{1} below. Proposition~\ref{prop2}, a special case of which states roughly that the $L^p$-Minkowski integral of shadow systems is also a shadow system, gives formal expression to Gronchi's idea.  With this in hand, we are able to provide the complete proof (``first alternative proof") we believe Gronchi envisaged.  Proposition~\ref{prop5} makes precise the natural statement that the Hausdorff limit of shadow systems is a shadow system.  The remaining results in Section~\ref{Lp BP} examine the hypothesis in Proposition~\ref{prop1} that $(K_t)_{t\in I}$ is a parallel chord movement, rather than just a standard shadow system. The relatively simple examples in Proposition~\ref{prop6} show that the full force of the parallel chord movement assumption really is needed in Proposition~\ref{prop1}. Proposition~\ref{prop7} describes a more elaborate example of a standard shadow system for which it is not even true that $V(\Gamma_p(K_t))$ is convex in $t$.

Proposition~\ref{prop2} actually applies to any Banach function space ${\mathcal E}(X,\mu)$ over a $\sigma$-finite measure space, not just to $L^p(X,\mu)$. Even the very special case when $X=\{x_1,x_2\}$ and $\mu$ is counting measure on $X$ is of interest, yielding extensions of Proposition~\ref{prop0}, the result of Bianchini and Colesanti that inspired Gronchi's remark, including
Orlicz and Orlicz--Lorentz versions; see Corollary~\ref{cor:M-addition} and Remarks~\ref{rem2} and~\ref{rem1}. The necessary background material on set additions
and Banach function spaces is provided in Sections~\ref{additions} and~\ref{Banach}.

In Section~\ref{M-difference}, we use the recent confirmation of Godbersen's conjecture by Kotrbat\'y and Mouamine \cite{KoMo} to prove in Theorem~\ref{MRS-thm} a sharp Rogers--Shephard inequality for $M$-addition, together with its equality condition.  The $M$-sum operation is a very general form of set addition; see Section~\ref{additions}.  This includes the classical inequality, the $L^p$ version in \cite{KoMo}, an Orlicz version previously only known in two dimensions, and others besides. See Remark~\ref{MRS-rem} for details and references.

The effort to follow Gronchi's remark led to the discovery of a new and very short proof (``second alternative proof") of Proposition~\ref{prop1}, and hence of the inequality \eqref{LPC}, in which we are able to give an explicit formula for the auxiliary compact convex set in $\R^{n+1}$ corresponding to $(\Gamma_p(K_t))_{t\in I}$.  In Section~\ref{general-centroid}, this approach is extended to a Banach function space setting.  The object of principal interest is the {\em law-invariant centroid body} $\Gamma_{\mathcal E_0}K$ of a convex body $K$ in $\R^n$ associated with a rearrangement-invariant Banach function space $\mathcal E_0=\mathcal E((0,1),\mathcal H^1)$ (see Section~\ref{Banach}). (The name reflects the fact that the support function $h_{\Gamma_{\mathcal E_0}K}(z)$ depends only on the probability distribution (or law) of the scalar random variable $x\mapsto x\cdot z$, where $x$ is uniformly distributed on $K$. A closely related construction, based on applying convex gauges to scalar products of random vectors, was considered by Molchanov and Turin \cite[Section~4 and Example~6.9]{MT}.) Law-invariant centroid bodies include the $L^p$ and Orlicz--Lorentz centroid bodies, as well as the Orlicz centroid bodies associated with even Orlicz functions.
The main results are Proposition~\ref{Eparallel}, a wide generalization of Proposition~\ref{prop1}, and Proposition~\ref{LIBPCthm}, proving what we call the {\em law-invariant Busemann--Petty centroid inequality} and, under an additional norm hypothesis, its equality condition. The inequality encompasses the corresponding $L^p$, symmetric Orlicz, and Orlicz--Lorentz inequalities.

In general, it is not easy to calculate $V(\Gamma_pK)$ for a convex body $K$ in $\R^n$.  However, the remarkable formula
\begin{equation}\label{eq19intro}
V(\Gamma_pK)^p=\frac{a_{n,p}}{V(K)^n}\int_K\cdots \int_K V([o,x_1,\dots,x_n])^p\,dx_1\cdots dx_n,
\end{equation}
where $a_{n,p}$ is a constant independent of $K$ and $[o,x_1,\dots,x_n]$ is the simplex with vertices at $o, x_1,\dots,x_n$, holds when $p=1$ and $p=2$. The former case is due to Petty \cite{Pet} (see also \cite[Theorem~9.1.5]{Gar06} and \cite[(10.69), p.~567]{S}) and the latter, when $\Gamma_2K$ is always an ellipsoid, usually called the {\em Legendre ellipsoid} of $K$, goes back to Blaschke (see \cite[Note~9.5]{Gar06}). The right-hand side $\Delta_p(K)$ of \eqref{eq19intro} (without the constant $a_{n,p}$) is sometimes called the {\em Busemann--Groemer functional}. Both $V(\Gamma_pK)$ and $\Delta_p(K)$ are important functionals in convex geometry, being the focus of the still unsolved {\em $L^p$-centroid body conjecture} and {\em Busemann--Groemer functional conjecture}, respectively. In \cite{Gupdate}, these are given the acronyms {\sf{LPCB$_{p}$}} and {\sf{BGF$_{p,n}$}}, respectively, with {\sf{1}} or {\sf{2}} appended for their versions applying to general $K$ or origin-symmetric $K$. The diagram in \cite[Figure~1]{Gupdate} indicates that the cases $p=1$ and $p=2$ of each of these four conjectures imply the hyperplane conjecture, confirmed recently by Klartag and Lehec \cite{KL}.

Campi and Gronchi \cite[p.~133]{CG2} note that \eqref{eq19intro} is not available when $p\neq 1, 2$, while Haddad \cite[p.~3]{Ha} goes further and remarks that \eqref{eq19intro} seems then not to be true, and that this was first observed by Gordon and Junge \cite{GJ}. Haddad is apparently referring to the measure version of \eqref{eq19intro}, namely
\begin{equation}\label{eq25intro}
V(Z_p(\mu))^p=b_{n,p}\int_{\R^n}\cdots\int_{\R^n}
|\det(x_1,\dots,x_n)|^p
\,d\mu(x_1)\cdots\,d\mu(x_n)=b_{n,p}\Delta_p(\mu),
\end{equation}
for every nondegenerate even Borel probability measure $\mu$ on $\R^n$ with finite $p$th moment.  Here the set $Z_p(\mu)$ is the $L^p$ zonoid generated by $\mu$, defined by \eqref{eq28} below.  (The case \(p=1\) of \eqref{eq25intro}, studied from a probabilistic point of view by Vitale \cite{Vit91}, is the starting point for substantial generalizations involving random determinants and the zonoid algebra \cite[Section 5.2]{BBLM}.) Recalling \cite[(0.13), p.~14]{Gar06} that
\begin{equation}\label{1121a}
|\det(x_1,\dots,x_n)|=n!\,V([o,x_1,\dots,x_n]),
\end{equation}
we see that \eqref{eq19intro} is a special case of \eqref{eq25intro}, by taking $\mu$ to be the even symmetrization of normalized Lebesgue measure on $K$ (see \eqref{eq1123a} below), and adjusting the constant appropriately.

However, Gordon and Junge do not actually settle the question as to whether \eqref{eq25intro} holds only when $p=1$ and $p=2$; instead, they provide strong numerical evidence that supports this statement.  To explain their results, for a convex body $K$ in $\R^n$ and a nondegenerate even Borel probability measure $\mu$ on $\R^n$ with finite $p$th moment, let
\begin{equation*}\label{eq26intro}
R_p(K)=\frac{V(\Gamma_pK)^p}{\Delta_p(K)}\quad{\text{and}}\quad R_p(\mu)=\frac{V(Z_p(\mu))^p}{\Delta_p(\mu)}.
\end{equation*}
In \cite[Remark~1.10 and Example~1.11]{GJ}, the authors use the latter expression and in our notation define $Q_p$ (in its continuous form) by
$$Q_p=\left(\frac{R_p(\nu_2)}{R_p(\gamma_2)}\right)^{1/p},$$
where $\gamma_n$ is the standard Gauss measure on $\R^n$ and $\nu_n$ is the average of Dirac measures at the outer unit normal vectors of the cube $C^n=[-1,1]^n$.  They find an explicit formula for $Q_p$ which satisfies $Q_1=Q_2=1$ and $\lim_{p\to \infty}Q_p=2/\pi$, and plot $Q_p$ using Mathematica.  The resulting graph on \cite[p.~20]{GJ} (see also Figure~1 below) indicates that $Q_p>1$ when $1<p<2$ and $Q_p<1$ when $p>2$, but they do not prove these inequalities, which of course would suffice to show that when $n=2$, \eqref{eq25intro} holds for all $\mu$ if and only if $p=1$ or $p=2$.  We begin Section~\ref{volume} by supplying the missing proof, and moreover showing that the analogous function $Q_{n,p}$ with $\gamma_2$ and $\nu_2$ replaced by $\gamma_n$ and $\nu_n$ behaves similarly.  (We observe in Remark~\ref{rem1123} that the same function $Q_{n,p}$ would result if $\gamma_n$ were replaced by normalized Lebesgue measure on $B^n$.)  The proof is in three steps:  Lemma~\ref{lemnn} gives an analytical expression for $Q_{n,p}$, Lemma~\ref{lemnn2} establishes its limiting behavior as $p\to\infty$, and Proposition~\ref{prop11} proves the required inequalities. This simultaneously finishes the study begun by Gordon and Junge and completely settles the question for measures.

The corresponding question for convex bodies is strictly harder.  It would be natural to define
\begin{equation*}\label{eq27intro}
Q(n,p)=\left(\frac{R_p(C^n)}{R_p(B^n)}\right)^{1/p},
\end{equation*}
with a view to proving that $Q(n,p)<1$ when $p>2$ and $Q(n,p)>1$ when $1<p<2$.  Of the three steps just mentioned, the second is carried out in Proposition~\ref{prop10}, which gives the limiting behavior of $Q(n,p)$ as $p\to\infty$.  Here there is an interesting connection with the still-unsolved Hadamard determinant problem.  When $n=2$, it is possible to find an explicit analytic formula for $Q(2,p)$, as well as an extremely elaborate proof of the desired inequalities; see the discussion after Proposition~\ref{prop10}.  But we were unable to find such a proof for general $n$, and for this reason consider instead the function $Q(n,p)$ in which the cube $C^n$ is replaced by a suitable perturbation of $B^n$.  Proposition~\ref{prop8} then provides a proof of the necessary inequalities, showing that \eqref{eq19intro} does indeed hold for all $K$ if and only if $p=1$ or $p=2$.

We acknowledge the extensive use of AI.  A full statement to this effect can be found at the end of the paper.

\section{Preliminaries}\label{preliminaries}

\subsection{Basic definitions and terminology}\label{basics}
	
As usual, $S^{n-1}$ denotes the unit sphere and $o$ the origin in Euclidean $n$-space $\R^n$.  Unless stated otherwise, we assume throughout that $n\ge 2$.   The standard orthonormal basis for $\R^n$ is $\{e_1,\dots,e_n\}$ and the Euclidean norm is denoted by $\|\cdot\|$.  The term {\em ball} in $\R^n$ will always mean a {\em closed} $n$-dimensional ball unless otherwise stated.  The unit ball in $\R^n$ will be denoted by $B^n$.  If $x,y\in \R^n$, we write $x\cdot y$ for the inner product and $[x,y]$ for the line segment with endpoints $x$ and $y$. If $x\in \R^n\setminus\{o\}$, then $x^{\perp}$ is the $(n-1)$-dimensional subspace orthogonal to $x$. Throughout the paper, the term {\em subspace} means a linear subspace.

If $1\le p<\infty$, the $l^p$ ball $B^n_p$ is defined by
\begin{equation}\label{1121c}
B^n_p=\Bigl\{x=(x_1,\dots,x_n)\in\R^n:
\left(\sum_{i=1}^n|x_i|^p\right)^{1/p}\le 1\Bigr\},
\end{equation}
and $B_\infty^n=[-1,1]^n$. Thus $B^n_2=B^n$, where we prefer the latter notation.
	
If $A$ is a set, we denote by $\cl A$, $\inte A$, $\relint A$, $\bd A$, and $1_A$ its {\it closure}, {\it interior}, {\it relative interior}, {\it boundary}, and {\it characteristic function}, respectively.  If $H$ is a line or plane in $\R^n$, then $A|H$ is the (orthogonal) projection of $A$ on $H$ and $x|H$ is the projection of a vector $x\in \R^n$ on $H$.
	
If $A$ and $B$ are sets in $\R^n$ and $t\in \R$, then we denote by $tA=\{tx:x\in A\}$ the {\em dilate} of $A$ by the factor $t$, and by
$$A+B=\{x+y: x\in A, y\in B\}$$
the {\em Minkowski sum} of $A$ and $B$.  We write $-A=(-1)A$ for the reflection of $A$ in the origin and call $A$ {\em origin symmetric} or {\it $o$-symmetric} if $-A=A$.  A set in $\mathbb R^n$ is called {\em $1$-unconditional} if it is symmetric in each coordinate hyperplane.
	
We write ${\mathcal H}^k$ for $k$-dimensional Hausdorff measure in $\R^n$, where $k\in\{1,\dots, n\}$.  We identify ${\mathcal H}^n$ with $n$-dimensional Lebesgue measure, write $V(K)={\mathcal H}^n(K)$ for the {\em volume} of a compact convex set $K$, and define $\kappa_n=V(B^n)$.  Similarly, on $S^{n-1}$ we identify ${\mathcal H}^{n-1}$ with the standard spherical measure.  The notation $dz$ will always mean $d{\mathcal{H}}^k(z)$ for the appropriate $k=1,\dots, n$.	

Let ${\mathcal{K}}^n$ denote the class of nonempty compact convex sets in $\R^n$. A {\em convex body} is a member of ${\mathcal{K}}^n$ with nonempty interior. If $K\subset\R^n$ is a nonempty closed convex set, then
$$
h_K(x)=\sup\{x\cdot y: y\in K\},
$$
for $x\in\R^n$, defines the {\it support function} $h_K$ of $K$. When $K$ contains the origin in its interior, the {\em polar body} $K^\circ$ of $K$ is defined by
\begin{equation}\label{polarbody}
K^\circ=\{x\in\R^n: x\cdot y\leq1 \ \text{for}\  y\in K \}.
\end{equation}
A convex body $K$ is called {\em smooth} \cite[p.~73]{S} if the supporting hyperplane at each point in $\bd K$ is unique, and {\em of class $C_+^2$} \cite[p.~115]{S} if $\bd K$ is of class $C^2$ as a submanifold of $\R^n$ and the Gauss curvature at each point in $\bd K$ is positive. The texts by Gruber \cite{Gru07} and Schneider \cite{S} contain a wealth of useful information about convex sets and related concepts.  In particular, the {\em surface area measure} $S(K,\cdot)$ of $K\in \cK^n$ is defined in \cite[p.~214]{S}; for an introduction, see \cite[Sections~A.1 and~A.2]{Gar06}.  Briefly, if $E$ is a Borel subset of $S^{n-1}$, then $S(K,E)={\cH}^{n-1}(g_K^{-1}(E))$, where $g_K^{-1}(E)$ is the set of points in $\bd K$ at which there is an outer unit normal vector in $E$.  Here $g_K$ is the {\em Gauss map} for $K$, which associates with each point in $\bd K$ the set of outer unit normal vectors at that point. When $K$ is a smooth convex body, $g_K:\bd K\to S^{n-1}$ is single-valued.

In Section~\ref{M-difference}, we shall also make use of the {\em mixed volume} $V(K_{i_1},\dots,K_{i_n})$ which arises in the expansion of $V(t_1K_1+\cdots+t_nK_n)$ as a homogeneous polynomial of degree $n$ in the parameters $t_1,\dots,t_n\ge 0$, where $K_1,\dots,K_n$ are compact convex sets in $\R^n$. We write $V(K,k;L,n-k)$ when there are $k$ copies of $K$ and $n-k$ copies of $L$. In particular, $V(K,n)=V(K)$.  See \cite[Appendix~A]{Gar06} for an introduction and \cite[Chapter~5]{S} for a full account.

The {\em standard Gauss measure} $\gamma_n$ on $\R^n$ is defined by
\begin{equation}\label{eq1121b}
\gamma_n(E)=\frac{1}{(2\pi)^{n/2}}\int_E\exp\left(-\frac12\|x\|^2\right)
\,dx,
\end{equation}
for each Borel set $E$ in $\R^n$.

Let $p\ge 1$ and let $\mu$ be an even Borel probability
measure on $\R^n$ with finite $p$th moment. Then the
{\em $L^p$ zonoid} $Z_p(\mu)$ has support function defined by
\begin{equation}\label{eq28}
h_{Z_p(\mu)}(u)^p=\int_{\R^n}|u\cdot x|^p\,d\mu(x),\quad u\in S^{n-1}.
\end{equation}
See \cite[Section~10.14]{S}.  This definition is unaffected if the word ``even" is omitted.  Indeed, if $\mu$ is any Borel probability measure on $\R^n$ with finite $p$th moment, let
\begin{equation}\label{eq1123a}
\mu_e=(\mu+\mu')/2,
\end{equation}
where $\mu'(E)=\mu(-E)$ for each Borel set $E$ in $\R^n$.  Then $\mu_e$ is even and $Z_p(\mu_e)=Z_p(\mu)$.

Let $p\ge 1$. The {\em $L^p$-centroid body} $\Gamma_pK$ of a convex body $K$ has support function defined by
\begin{equation}\label{pcentroid}
h_{\Gamma_pK}(u)^p=\frac{1}{V(K)}\int_K|u\cdot x|^p\,dx,\quad u\in S^{n-1}.
\end{equation}
See \cite[p.~380]{Gar06}.  This definition differs from that of Campi and Gronchi \cite{CG} and Schneider \cite[(10.71), p.~567]{S}, who divide by a constant factor $c_{n,p}$ chosen so that $\Gamma_pB^n=B^n$. (Schneider also allows $K$ to be a star body.)  By taking $\mu$ to be normalized Lebesgue measure on $K$, we see that an $L^p$-centroid body is an $L^p$ zonoid.

We shall make use of the beta function formulas
\begin{equation}\label{eq:beta}
 B(a,b)=\int_0^1s^{a-1}(1-s)^{b-1}\,ds
 =\frac{\Gamma(a)\Gamma(b)}{\Gamma(a+b)},
 \qquad B(a+1,b)=\frac{a}{a+b}B(a,b),
\end{equation}
for $a,b>0$.

\subsection{Additions}\label{additions}

If $K, L \in {\cK}^n$ and $M\in {\cK}^2$ with $M\subset [0,\infty)^2$, the {\em $M$-sum} of $K$ and $L$ is the compact convex set
$$
 K\oplus_M L=\{ax+by:x\in K,\ y\in L,\ (a,b)\in M\}
$$
with support function
\begin{equation}\label{Msupp}
 h_{K\oplus_M L}(x)=h_M(h_K(x),h_L(x)),~\quad x\in\mathbb R^n;
\end{equation}
see \cite[Theorems~6.1(i) and~6.5(i)]{GHW0}. If instead $M\in {\cK}^2$ is 1-unconditional, write $M_+=M\cap[0,\infty)^2$. When $o\in K\cap L$, the previous formula for $K\oplus_{M_+}L$ holds with $h_M$ in place of $h_{M_+}$. For convenience, in this situation we shall write $K\oplus_M L$ instead of $K\oplus_{M_+}L$.  In this context, $M$-addition was introduced by V.~Y.~Protasov; see \cite{GHW0} for a full account and references.

Let $\varphi:[0,\infty)^2\to[0,\infty)$ be convex and nondecreasing
in each variable, with $\varphi(0,0)=0$ and
$\varphi(1,0)=\varphi(0,1)=1$. If $o\in K\cap L$, the {\em Orlicz sum} $K+_\varphi L$ is defined by
$$
 h_{K+_\varphi L}(x)=\inf\left\{\lambda>0:
 \varphi\left(\frac{h_K(x)}{\lambda},
              \frac{h_L(x)}{\lambda}\right)\le 1\right\},
 ~\quad x\in\mathbb R^n;
$$
see \cite[Section~5]{GHW}. In particular, taking
$\varphi(s,t)=s^p+t^p$, $p\ge 1$, yields the $L^p$-Minkowski sum. When $p=1$, the $L^p$-Minkowski sum is the ordinary Minkowski sum and hence is defined for arbitrary $K,L\in{\cK}^n$.

By \cite[Theorem~5.3]{GHW}, $K+_\varphi L=K\oplus_{M_+}L$,
where $M=J_\varphi^\circ$ is the polar body of the $1$-unconditional
convex body $J_\varphi=\{(s,t)\in\mathbb R^2:\varphi(|s|,|t|)\le 1\}$. Conversely, if $M$ is a $1$-unconditional convex body in $\R^2$ with $e_1,e_2\in\partial M$, then $K\oplus_{M_+}L=K+_\varphi L$ with $\varphi=h_M|_{[0,\infty)^2}$; see
\cite[Corollary~5.7 and Remark~5.8]{GHW}. Without the normalization
on $M$, the same conclusion holds if the normalization on $\varphi$
is dropped and $\varphi$ is positive away from the origin.

Another special case of $M$-addition is obtained by taking
$M$ to be the polar of the unit ball of the restriction
to $\R^2$ of the Luxemburg norm of an Orlicz--Lorentz
sequence space \cite[Section~5, p.~257]{KLR}. Explicitly,
this norm is given by
$$
N(s,t)=\inf\left\{\lambda>0:
\omega_1\,\varphi\left(\frac{\max\{|s|,|t|\}}{\lambda}\right)
+\omega_2\,\varphi\left(\frac{\min\{|s|,|t|\}}{\lambda}\right)
\le 1\right\},
$$
where $\omega_1\ge\omega_2>0$ and
$\varphi:[0,\infty)\to[0,\infty)$ is convex and strictly
increasing, with $\varphi(0)=0$. Then $M$ is
$1$-unconditional and $h_M=N$. Taking
$\omega_1=\omega_2=1$ and $\varphi(1)=1$ yields
Orlicz addition associated with the function
$(s,t)\mapsto\varphi(s)+\varphi(t)$.

\subsection{Banach function spaces}\label{Banach}

Let $(X,\mu)$ be a $\sigma$-finite measure space, and let $L^0(X,\mu)$ denote the real-valued measurable functions that are finite almost everywhere, identified when equal almost everywhere. A
{\em Banach function space} $\mathcal E(X,\mu)$ on $(X,\mu)$ is a linear subspace of $L^0(X,\mu)$ that is a Banach space with norm
$\|\cdot\|_{\mathcal E(X,\mu)}$, satisfying the following conditions:

\smallskip

(i) There exists an $f\in\mathcal E(X,\mu)$ such
that $f>0$ almost everywhere.

(ii) (Ideal property.) If $f\in\mathcal E(X,\mu)$ and
$g\in L^0(X,\mu)$ satisfy $|g|\le |f|$ almost everywhere, then
$g\in\mathcal E(X,\mu)$ and
$\|g\|_{\mathcal E(X,\mu)}\le\|f\|_{\mathcal E(X,\mu)}$.

\smallskip

Here we follow Lorist and Nieraeth \cite[p.~251 and Proposition~2.5]{LN}, whose formulation is less restrictive than the classical one in Bennett and Sharpley \cite[Chapter~1, Section~1]{BenS}.

The {\em distribution function} of $f\in L^0(X,\mu)$ is defined by
\begin{equation}\label{distf}
 d_f(t)=\mu(\{x\in X:|f(x)|>t\}),~\quad t\ge 0.
\end{equation}
Two functions, possibly defined on different measure spaces, are called {\em equimeasurable} if their distribution functions coincide. A Banach function space $\mathcal E(X,\mu)$ is called {\em rearrangement invariant} if whenever $f\in\mathcal E(X,\mu)$ and $g\in L^0(X,\mu)$ are equimeasurable, then $g\in\mathcal E(X,\mu)$ and $\|g\|_{\mathcal E(X,\mu)}=\|f\|_{\mathcal E(X,\mu)}$. (Cf. \cite[Definition~4.1, p.~59]{BenS}; the definition there uses nonnegative functions, but this suffices in view of the ideal property (ii).) For example, the spaces $L^p(X,\mu)$, $1\le p\le\infty$, are rearrangement-invariant Banach function spaces.

If $(X,\mu)$ is a probability space and $f\in L^0(X,\mu)$, the {\em decreasing rearrangement} $f^*$ of $f$ is the nonnegative nonincreasing right-continuous function on $(0,1)$ defined by
\begin{equation}\label{fstar}
 f^*(s)=\inf\{t\ge 0:d_f(t)\le s\},
 ~\quad 0<s<1.
\end{equation}
See \cite[Definition~1.5, p.~39 and Proposition~1.7, p.~41]{BenS}. With respect to Lebesgue measure on $(0,1)$, the function $f^*$ is equimeasurable with $f$. In particular, two functions on possibly different probability spaces are equimeasurable if and only if their decreasing rearrangements coincide.

Of particular interest to us are rearrangement-invariant Banach function spaces on $(0,1)$ with respect to Lebesgue measure. For brevity, we write $\mathcal E_0$ for $\mathcal E((0,1),\mathcal H^1)$. When $\mathcal E_0$ is rearrangement invariant, we have
$\|f\|_{\mathcal E_0}=\|f^*\|_{\mathcal E_0}$ for $f\in\mathcal E_0$. From rearrangement invariance and property (i),
it can be shown (see \cite[Remark~2.7]{LN}) that $1\in\mathcal E_0$.
The ideal property (ii) therefore implies that
$L^\infty(0,1)\subset\mathcal E_0$ and gives the useful estimate
\begin{equation}\label{1126a}
 \|f\|_{\mathcal{E}_0}\le \|1\|_{\mathcal{E}_0}\|f\|_{\infty}
\end{equation}
for $f\in L^\infty(0,1)$.

An important class of rearrangement-invariant Banach function spaces on $(0,1)$ is provided by the Orlicz--Lorentz spaces, which include the Orlicz spaces. Let $\varphi:[0,\infty)\to[0,\infty)$ be convex and strictly increasing, with $\varphi(0)=0$, and let $\omega$ be a positive nonincreasing integrable function on $(0,1)$. The Orlicz--Lorentz space $\Lambda_{\varphi,\omega}$ (see \cite[p.~233]{KLR}) consists of the functions $f\in L^0(0,1)$ for which the Luxemburg norm
\begin{equation}\label{Luxemburg}
 \|f\|_{\varphi,\omega}
 =\inf\left\{\lambda>0:
 \int_0^1\varphi\left(\frac{f^*(r)}{\lambda}\right)
 \omega(r)\,dr\le1\right\}
\end{equation}
is finite. This is a Banach function space (see \cite[(1.3), p.~233]{KLR}) and rearrangement invariance is immediate from the definition of the norm. Taking $\omega\equiv1$ yields the Orlicz
space, and then setting $\varphi(r)=r^p$, $p\ge1$, yields $L^p(0,1)$.

For later use (see Remark~\ref{Einterpretations}(iii)), we observe that if $\varphi$ is strictly convex, the restriction of the norm \eqref{Luxemburg} to $L^\infty(0,1)$ is strictly convex. To see this, let
$$
 J(a)=\int_0^1 a^*(r)\omega(r)\,dr,
$$
the norm of the Lorentz space $\Lambda_\omega$ \cite[p.~233]{KLR}. If $0\le a\le b$ almost everywhere and $a$ and $b$ are bounded and differ on a set of positive measure, then $a^*\le b^*$ and
$\int_0^1 a^*(r)\,dr<\int_0^1 b^*(r)\,dr$. Since $\omega>0$, we have $J(a)<J(b)$. Now let $f$ and $g$ be distinct bounded functions
of unit Luxemburg norm and write $\rho(f)=J(\varphi(|f|))$. By the strict convexity of $t\mapsto\varphi(|t|)$ and the strict monotonicity and convexity of $J$,
$$
 \rho((f+g)/2)<(\rho(f)+\rho(g))/2=1.
$$
Here we used the fact that the modular $\rho$ of a bounded function of unit Luxemburg norm is one, which follows from \eqref{Luxemburg} and continuity of $\rho$ under scalar multiplication of bounded
functions. By the same continuity, $\|(f+g)/2\|_{\varphi,\omega}<1$, as required.

\subsection{Shadow systems and related concepts}\label{shadow systems}

Let $A\subset \R^n$ be a bounded set. A family
\begin{equation}\label{eqfirst}
K_t=\conv\{a_j+\lambda_jtv: a_j\in A, \lambda_j\in \R, j\in J\},\quad t\in I
\end{equation}
where $J$ is an arbitrary index set, $v\in S^{n-1}$, and $I$ is a nondegenerate interval in $\R$, is called a {\em linear parameter system} along the direction $v$. For each such system there is a closed convex set $\widetilde{K}$ in $\R^{n+1}$, defined by
\begin{equation}\label{2}
\widetilde{K}=\cl\conv\{a_j+\lambda_je_{n+1}: j\in J\},
\end{equation}
such that $\cl K_t$ is the closure of the projection of $\widetilde{K}$ on $e_{n+1}^{\perp}$ along the direction $e_{n+1}-tv$. See \cite[Section~10.4]{S}.  When each $K_t\in{\cK}^n$, we have $\widetilde K\in{\cK}^{n+1}$ and the previous two closures are unnecessary. Conversely, the projections of any $\widetilde K\in{\cK}^{n+1}$ on $e_{n+1}^\perp$ along
the directions $e_{n+1}-tv$, $t\in I$, form a linear parameter system consisting of sets in ${\cK}^n$; see \cite[Proposition~2.1]{BC}, noting that there the closed convex hull should be used in the second line of the proof. In view of this, like many authors we shall define a {\em shadow system} to be a linear parameter system consisting of sets in ${\cK}^n$, although the original definition of Shephard \cite{Sh} (see also Schneider \cite[pp.~541--542]{S}), in which $-tv$ is replaced by an arbitrary vector in $\R^n$, is more general.

Let $K\in {\cK}^n$ and let $(K_t)$ be a shadow system along a direction $v$, where
\begin{equation}\label{1}
K_t=\conv\{x+\beta(x)tv: x\in K\}\in {\cK}^n
\end{equation}
for $t\in I$ and $\beta:K\to\R$ is bounded. Bianchini and Colesanti \cite[p.~2579]{BC} call this a continuous movement.  We prefer to use the term {\em standard shadow system}, since on the one hand, the sets $K_t$ in any shadow system are continuous in $t$ with respect to the Hausdorff metric, and on the other hand, the function $\beta$ in \eqref{1} need not be continuous.

The very useful formula
\begin{equation}\label{eq9}
h_{K_t}(u)=h_{\widetilde{K}}(u+t(u\cdot v)e_{n+1}),\quad u\in S^{n-1}
\end{equation}
was proved by Campi and Gronchi \cite[(5), p.~2398]{CG3} for standard shadow systems, but the same proof works for general shadow systems.

Many applications of shadow systems are driven by their close relationship to Steiner symmetrization.  This arises via special shadow systems $(K_t)$ called {\em parallel chord movements}, which are such that
\begin{equation}\label{3}
K_t=\conv\{x+\beta(x|v^{\perp})tv: x\in K\}=\{x+\beta(x|v^{\perp})tv: x\in K\},
\end{equation}
where $\beta$ is bounded and Borel measurable on
$K|v^\perp$. Thus the points in any given chord of $K$ parallel to $v$ move with the same speed.  It is vital that the convex hull in \eqref{3} has no effect. In this case, by the Cavalieri principle, we have $V(K_t)=V(K)$ for all $t\in I$.  Suppose $K$ is defined by
$$K=\{x+sv\in \R^n: x\in K|v^{\perp}, g(x)\le s\le f(x)\}$$
and we define
\begin{equation}\label{eq8}
K_t=\{x+sv\in \R^n: x\in K|v^{\perp}, g(x)\le s+t(f(x)+g(x))/2\le f(x)\},
\end{equation}
for $t\in [0,2]$.  Here the speed function is $\beta=-(f+g)/2$, which is bounded and Borel measurable on $K|v^\perp$.  Then $K_0=K$, $K_1=S_vK$, and $K_2=K^v$, where $S_vK$ is the {\em Steiner symmetral of $K$ in the direction $v$} and $K^v$ is the reflection of $K$ in $v^{\perp}$.

We record for later use the following lemma.

\begin{lem}\label{lem1}
If $(K_t)_{t\in I}$ is a parallel chord movement along the direction $v\in S^{n-1}$ given by \eqref{3} and $f$ is an integrable function on $\R^n$, then
$$\int_{K_t}f(x)\,dx=\int_{K}f(y+\beta(y|v^{\perp})tv)\,dy,$$
for each $t\in I$.
\end{lem}

\begin{proof}
Let $t\in I$ and let $T_t(y)=y+\beta(y|v^{\perp})tv$ for each $y$.  Then $T_t$ is a translation on the line through $y$ parallel to $v$.  By Fubini's theorem,
$$\int_{K_t}f(x)\,dx=\int_{K}f(T_t(y))\,dy$$
and the result follows.
\end{proof}

On taking $A=J=K$, $a_j=j$, and $\lambda_j=\beta(j)$ in \eqref{eqfirst}, it is clear that a standard shadow system is indeed a shadow system.  The converse is not true, as the following result shows.

\begin{prop}\label{propshadow}
There are shadow systems that are not standard shadow systems. However, a shadow system such that $a_j\mapsto \lambda_j$, $j\in J$, is a (single-valued) function is a standard shadow system.
\end{prop}

\begin{proof}
Let $A=B^n$, let $v=e_1$, and set $I=[0,2]$ and $J=S^{n-1}\cup\{1,2\}$ as the index set.  Let $a_u=u$ if $u\in S^{n-1}$ and $a_1=a_2=o$, and set $\lambda_u=0$ for $u\in S^{n-1}$, $\lambda_1=-1$, and   $\lambda_2=1$. Then \eqref{eqfirst} gives
$$K_t=\conv\{S^{n-1},-te_1,te_1\}=\conv(B^n\cup[-te_1,te_1]),\quad t\in [0,2].$$
If $(K_t)$ is a standard shadow system, then \eqref{1} implies that
$$\conv\{x+\beta(x)te_1: x\in K\}=\conv(B^n\cup[-te_1,te_1]),\quad t\in [0,2].$$
When $t=0$, this gives $K=B^n$, and then for $1<t\le 2$, we obtain
\begin{equation}\label{eq11}
\conv\{x+\beta(x)te_1: x\in B^n\}=\conv(B^n\cup[-te_1,te_1]).
\end{equation}
In particular,
\begin{equation}\label{eq12}
-t\le x\cdot e_1+\beta(x)t\le t,
\end{equation}
for all $x\in B^n$ and $t\in (1,2]$. Suppose $t_0\in (1,2)$. By \eqref{eq11}, there exists $x_0\in B^n$ such that $x_0\cdot e_1+t_0\beta(x_0)=t_0$.  Since the function $f(t)=x_0\cdot e_1+t\beta(x_0)-t$, $t\in (1,2)$, is nonpositive by \eqref{eq12} and affine with $f(t_0)=0$, we must have $f\equiv 0$ on $(1,2)$, yielding $x_0\cdot e_1=0$ and $\beta(x_0)=1$. Since $t_0e_1$ is the unique point of the right-hand side of \eqref{eq11} with first coordinate $t_0$, we have $x_0+t_0e_1=t_0e_1$, so $x_0=o$ and $\beta(o)=1$.  Now by \eqref{eq11} again, there must exist an $x_0'\in B^n$ such that $x_0'\cdot e_1+t_0\beta(x_0')=-t_0$.  Considering the function $g(t)=x_0'\cdot e_1+t\beta(x_0')+t$ and using \eqref{eq12}, we similarly obtain $x_0'=o$ and $\beta(o)=-1$.  This contradiction proves the first statement of the proposition.

Suppose that $(K_t)$ is a shadow system defined by \eqref{eqfirst}, such that $a_j\mapsto \lambda_j$, $j\in J$, is a (single-valued) function.  Let
$$K=\widetilde{K}|e_{n+1}^{\perp}=\cl\conv\{a_j, j\in J\},$$
where $\widetilde{K}$ is as in \eqref{2}. If $x\in K$, the set $\{s\in \R:(x,s)\in \widetilde{K}\}\neq\emptyset$.  For each $x\in K$, choose $\beta(x)$ such that $(x,\beta(x))\in \widetilde{K}$, where $\beta(x)=\lambda_j$ if $x=a_j$ but is arbitrary otherwise.  Note that $\beta$ is bounded since $\widetilde{K}$ is compact. We have
$$\widetilde{K}=\cl\conv\{(a_j,\lambda_j), j\in J\}\subset \cl \conv\{(x,\beta(x)): x\in K\}\subset \widetilde{K},$$
so $\widetilde{K}=\cl \conv\{(x,\beta(x)): x\in K\}$.

For $t\in I$, let $\pi_t(x,s)=x+stv$. By \eqref{eqfirst},
$$K_t=\conv\{\pi_t(a_j,\lambda_j):j\in J\}\subset
\conv \{\pi_t(x,\beta(x)):x\in K\}\subset \pi_t(\widetilde{K})=K_t,$$
where the previous equality is due to the fact that $K_t\in {\cK}^n$ and is therefore closed.  This proves that $(K_t)$ is a standard shadow system.
\end{proof} 

\section{A study of the Campi--Gronchi result, Proposition~\ref{prop1}}\label{Lp BP}

The following result was first proved for $p=1$ by Campi and Gronchi \cite[Lemma~1]{CG2}.

\begin{prop}\label{prop0}
{\em (Bianchini and Colesanti \cite[Theorem~2.3]{BC}.)} Let $p\ge 1$ and let $(K_t)_{t\in I}$ and $(L_t)_{t\in I}$ be shadow systems along a direction $v\in S^{n-1}$.  If $p>1$, assume that $o\in K_t$ and $o\in L_t$ for each $t\in I$. Then $(K_t+_p L_t)$ is a shadow system along $v$, where $+_p$ denotes the $L^p$-Minkowski sum.
\end{prop}

The assumption in the second sentence of Proposition~\ref{prop0} was omitted in \cite[Theorem~2.3]{BC}, but it is in general necessary since otherwise the support functions may be negative.  For the principal applications, which involve Steiner symmetrization, the extra hypothesis is not a serious restriction.  Also, when $p>1$, the sets $\widetilde{K}$ and $\widetilde{L}$ in the proof of \cite[Lemma~2.4]{BC} must be replaced by their convex hulls with the origin; see the proof of Proposition~\ref{prop2} below.

As was mentioned in the introduction, Gronchi \cite[pp.~261--262]{BG} suggested a short route to Proposition~\ref{prop1}. Specifically, in \cite[p.~261]{BG}, Proposition~\ref{prop0} is noted.  Then, in \cite[p.~262]{BG}, it is remarked that

\smallskip

``If we consider the shadow system ${K_t}$, $t\in [0,2]$ defined in (5.20), each segment joining $o$ to a moving point $x\in K$ is a shadow system, and their $p$-sum (better their $p$-integral) $\Gamma_pK_t$ is a shadow system too."

\smallskip

Here (5.20) is essentially \eqref{eq8} above.  In order to clarify this remark, we begin by proving the following wide generalization of Proposition~\ref{prop0}, which corresponds to taking $\mathcal E(X,\mu)=L^p(\{x_1,x_2\},\delta_{x_1}+\delta_{x_2})$, $p\ge 1$. See Section~\ref{Banach} for the definition of a Banach function space.

\begin{prop}\label{prop2}
Let $(X,\mu)$ be a $\sigma$-finite measure space and let $\mathcal E(X,\mu)$ be a Banach function space on $(X,\mu)$. Suppose that for each $x\in X$,
$(K(x)_t)_{t\in I}$ is a shadow system in $\R^n$ along a direction
$v\in S^{n-1}$, and let $\widetilde{K(x)}$ be the corresponding
compact convex set in $\R^{n+1}$ defined by \eqref{2}. Suppose that
the function $x\mapsto h_{\widetilde{K(x)}}(w)$ belongs to
$\mathcal E(X,\mu)$ for each $w\in\R^{n+1}$. Assume in addition that
$o\in K(x)_t$ for each $x\in X$ and $t\in I$. For $t\in I$, let
$C_t\in {\cK}^n$ have support function $h_{C_t}$ defined by
\begin{equation}\label{eq7}
h_{C_t}(z)=\left\|x\mapsto h_{K(x)_t}(z)\right\|_{\mathcal E(X,\mu)},
\end{equation}
for each $z\in\R^n$. Then $(C_t)_{t\in I}$ is a shadow system along $v$.

When $\mathcal E(X,\mu)=L^1(X,\mu)$, the assumption that
$o\in K(x)_t$ may be dropped if the norm in \eqref{eq7} is replaced by integration over $X$.
\end{prop}

\begin{proof}
Let $\overline{K(x)}=\conv(\widetilde{K(x)}\cup\{o\})$. Then
$$
h_{\overline{K(x)}}(w)=\max\{h_{\widetilde{K(x)}}(w),0\},
\quad w\in\R^{n+1}.
$$
It follows from the ideal property of $\mathcal E(X,\mu)$ (see (ii) in Section~\ref{Banach}) that
$x\mapsto h_{\overline{K(x)}}(w)$ belongs to $\mathcal E(X,\mu)$ for
each $w\in\R^{n+1}$. Moreover, by \eqref{eq9},
\begin{equation}\label{eq17}
 h_{K(x)_t}(u)=h_{\overline{K(x)}}(u+t(u\cdot v)e_{n+1}),
 \quad u\in S^{n-1},\ t\in I.
\end{equation}
Indeed, this follows from $o\in K(x)_t$, since then $h_{K(x)_t}(u)\ge0$.

Define
$$
h_{\widetilde C}(w)=
\left\|x\mapsto h_{\overline{K(x)}}(w)\right\|_{\mathcal E(X,\mu)},
\quad w\in\R^{n+1}.
$$
Positive homogeneity follows directly from that of the norm. For
$w_1,w_2\in\R^{n+1}$, the subadditivity of support functions gives
$$
0\le h_{\overline{K(x)}}(w_1+w_2)
\le h_{\overline{K(x)}}(w_1)+h_{\overline{K(x)}}(w_2).
$$
The ideal property and the triangle inequality for $\mathcal E(X,\mu)$ therefore imply that
$$
h_{\widetilde C}(w_1+w_2)
\le h_{\widetilde C}(w_1)+h_{\widetilde C}(w_2).
$$
Thus $h_{\widetilde C}$ is a finite sublinear function, and hence the support function of a $\widetilde C\in {\cK}^{n+1}$.

For $u\in S^{n-1}$ and $t\in I$, we apply \eqref{eq17} and then
\eqref{eq7} to obtain
\begin{align*}
h_{\widetilde C}(u+t(u\cdot v)e_{n+1})
&=\left\|x\mapsto h_{\overline{K(x)}}
       (u+t(u\cdot v)e_{n+1})\right\|_{\mathcal E(X,\mu)}\\
&=\left\|x\mapsto h_{K(x)_t}(u)\right\|_{\mathcal E(X,\mu)}
 =h_{C_t}(u).
\end{align*}
This and \eqref{eq9} show that $(C_t)_{t\in I}$ is a shadow system
along $v$.

For the final assertion, define instead
$$
 h_{\widetilde C}(w)=
 \int_X h_{\widetilde{K(x)}}(w)\,d\mu(x),
 \quad w\in\R^{n+1}.
$$
This is a finite sublinear function, since positive homogeneity and subadditivity follow directly by integration.
By \eqref{eq9},
$$
\begin{aligned}
 h_{\widetilde C}(u+t(u\cdot v)e_{n+1})
 &=\int_X h_{\widetilde{K(x)}}
       (u+t(u\cdot v)e_{n+1})\,d\mu(x)\\
 &=\int_X h_{K(x)_t}(u)\,d\mu(x)
 =h_{C_t}(u),
\end{aligned}
$$
for $u\in S^{n-1}$ and $t\in I$, and the conclusion follows as before.
\end{proof}

See Section~\ref{additions} for the definition of $M$-addition.

\begin{cor}\label{cor:M-addition}
Let $M$ be a $1$-unconditional convex body in $\mathbb R^2$ and
let $(K_t)_{t\in I}$ and $(L_t)_{t\in I}$ be shadow systems along
a direction $v\in S^{n-1}$. Assume that $o\in K_t$ and $o\in L_t$
for each $t\in I$. Then $(K_t\oplus_M L_t)_{t\in I}$ is a shadow
system along $v$, where $\oplus_M$ denotes $M$-addition.
\end{cor}

\begin{proof}
Let $X=\{x_1,x_2\}$ and let $\mu=\delta_{x_1}+\delta_{x_2}$ be counting measure on $X$. Since $M$ is an origin-symmetric convex body, its support function $h_M$ is a norm on $\mathbb R^2$.  Moreover, since $M$ is $1$-unconditional, $h_M(a_1,a_2)=h_{M_+}(|a_1|,|a_2|)$, where $M_+=M\cap [0,\infty)^2$. Thus $h_M(a_1,a_2)$ is nondecreasing in each of $|a_1|$ and $|a_2|$, so the norm $h_M$ satisfies the ideal property {\rm (ii)} in Section~\ref{Banach}. Hence $\mathcal E(X,\mu)=L^0(X,\mu)$, equipped with the norm
$$
 \|f\|_{\mathcal E(X,\mu)}=h_M(f(x_1),f(x_2)),
$$
is a Banach function space. Taking $K(x_1)_t=K_t$ and
$K(x_2)_t=L_t$, we see that the hypotheses of
Proposition~\ref{prop2} are satisfied. The support function defined by \eqref{eq7} is then
$$
 \left\|x\mapsto h_{K(x)_t}(z)\right\|_{\mathcal E(X,\mu)}
 =h_M(h_{K_t}(z),h_{L_t}(z))
 =h_{K_t\oplus_{M}L_t}(z),
$$
for $z\in\R^n$. The result therefore follows from
Proposition~\ref{prop2}.
\end{proof}

\begin{rem}\label{rem2}
{\em (i) Taking $(X,\mu)$ to be $\{1,\ldots,m\}$ with counting measure, and setting $K(i)_t=[o,w_i+\beta_i tv]$, where $w_i\in\mathbb R^n$ and $\beta_i\in\mathbb R$, in the $L^p$ case of Proposition~\ref{prop2}, we recover Weberndorfer's result \cite[Theorem~3.2]{Web} that asymmetric $L^p$-zonotopes associated with shadow systems of finite multisets themselves form shadow systems.

(ii) Since Orlicz addition is a special case of $M$-addition (see Section~\ref{additions}), Corollary~\ref{cor:M-addition} includes the Orlicz version of Proposition~\ref{prop0} due to Chen, Xu, and Yang \cite[Theorem~2.3]{CXY}.  In view of the last paragraph of Section~\ref{additions}, the Luxemburg norms of Orlicz--Lorentz sequence spaces restricted to $\R^2$ also give special cases of the corollary. \qed}
\end{rem}

In applying Proposition~\ref{prop2} to prove Proposition~\ref{prop1}, an apparent obstacle is that the measure space associated with $\Gamma_p(K_t)$ varies with $t$. However, remarks in a PowerPoint presentation by Gronchi indicate that he probably had in mind the following argument, in which this difficulty is overcome by Lemma~\ref{lem1}.

\medskip

\noindent{{\em First alternative proof of Proposition~\ref{prop1}}} (\`a la Gronchi). Let $p\ge 1$ and let $(K_t)_{t\in I}$ be a parallel chord movement of a convex body $K$ along a direction $v\in S^{n-1}$, as in \eqref{3}. For each $y\in K$, let
$$
 K(y)_t=[-(y+t\beta(y|v^\perp)v), y+t\beta(y|v^\perp)v].
$$
Then $(K(y)_t)_{t\in I}$ is a shadow system along $v$. To see this, in \eqref{eqfirst}, take $J=\{1,2\}$, $a_1=y$, $a_2=-y$, $\lambda_1=\beta(y|v^\perp)$, and $\lambda_2=-\beta(y|v^\perp)$. Then $K(y)_t=\conv\{a_j+\lambda_jtv:j\in J\}$, as required. Moreover, $o\in K(y)_t$ for each $t\in I$ and
$h_{K(y)_t}(x)=|x\cdot(y+t\beta(y|v^\perp)v)|$, for $x\in \R^n$.
Let $\mu_K$ be normalized Lebesgue measure on $K$. Since $V(K_t)=V(K)$, Lemma~\ref{lem1} gives
\begin{eqnarray}\label{eq15}
h_{\Gamma_p(K_t)}(u)^p
 &=&\frac{1}{V(K_t)}\int_{K_t}|u\cdot x|^p\,dx
=\frac{1}{V(K)}\int_K |u\cdot(y+t\beta(y|v^\perp)v)|^p\,dy
 \nonumber\\
&=&\int_K h_{K(y)_t}(u)^p\,d\mu_K(y).
\end{eqnarray}

The compact convex set in $\R^{n+1}$ defined by \eqref{2} corresponding to $(K(y)_t)$ is
$$
 \widetilde{K(y)}
 =[-(y,\beta(y|v^\perp)),(y,\beta(y|v^\perp))].
$$
Thus, for $(x,s)\in\R^n\times\R$,
$$
 h_{\widetilde{K(y)}}(x,s)
 =|x\cdot y+s\beta(y|v^\perp)|.
$$
Since $K$ is compact and $\beta$ is bounded and measurable, this is a bounded measurable function of $y\in K$ and hence belongs to $L^p(K,\mu_K)$. Consequently, by \eqref{eq15}, Proposition~\ref{prop2} applies with $X=K$ and $\mathcal E(K,\mu)=L^p(K,\mu_K)$, and shows that $(\Gamma_p(K_t))_{t\in I}$ is a shadow system along $v$.
\qed

\medskip

We are not aware of the following basic result in the literature.

\begin{prop}\label{prop5}
Let $(K^i_t)$, $t\in I$, $i\in \N$, be shadow systems along a direction $v\in S^{n-1}$ such that for each $t\in I$, $K^i_t\to L_t$ as $i\to\infty$ in the Hausdorff metric.  Then $(L_t)$, $t\in I$, is a shadow system along $v$.
\end{prop}

\begin{proof}
By \cite[Proposition~2.1]{BC}, for each $i\in \N$, there is a $\widetilde{K}_i\in {\cK}^{n+1}$, as in \eqref{2}, such that $\pi_{t,v}\widetilde{K}_i=K^i_t$, where $\pi_{t,v}:\R^{n+1}\to e_{n+1}^{\perp}\cong \R^n$ is the projection along the direction $e_{n+1}-tv$. Choose $t_1\neq t_2$ in $I$.  Since $K^i_{t_m}\to L_{t_m}$ as $i\to\infty$, $m=1,2$, the sets $K^i_{t_1}$ and $K^i_{t_2}$, $i\in \N$, are uniformly bounded.

We claim that the sets $\widetilde{K}_i$, $i\in\N$, are uniformly bounded.  To see this, let $(x,s)\in \widetilde{K}_i$.  Then $y_1=x+st_1v\in K^i_{t_1}$ and $y_2=x+st_2v\in K^i_{t_2}$. Therefore
$$|s|=\frac{\|y_2-y_1\|}{|t_2-t_1|}\le \frac{\|y_1\|+\|y_2\|}{|t_2-t_1|},$$
so $s$ is bounded independently of $i$.  Then $x=y_1-st_1v$ is also bounded independently of $i$.  Consequently, there is a ball $B$ in $\R^{n+1}$ such that $\widetilde{K}_i\subset B$ for all $i\in \N$, proving the claim.

By Blaschke's selection theorem, there is a subsequence $\widetilde{K}_{i_j}$ and a $\widetilde{L}\in {\cK}^{n+1}$ such that $\widetilde{K}_{i_j}\to \widetilde{L}$ as $j\to\infty$ in the Hausdorff metric.  Since $\pi_{t,v}$ is continuous with respect to the Hausdorff metric, we have $\pi_{t,v}\widetilde{K}_{i_j}\to \pi_{t,v}\widetilde{L}$ as $j\to \infty$.  But $\pi_{t,v}\widetilde{K}_{i_j}=K^{i_j}_t\to L_t$ as $j\to \infty$.  It follows that $L_t=\pi_{t,v}\widetilde{L}$ for each $t\in I$, proving that $(L_t)$, $t\in I$, is a shadow system along $v$.
\end{proof}

It should be possible to utilize Lemma~\ref{lem1} and the previous result to obtain a different proof of Proposition~\ref{prop1}, based on the idea that $L^p$-Minkowski integrals are limits of finite $p$-Minkowski Riemann sums. However, making this idea precise requires some work. We shall instead give a new short proof in
Section~\ref{general-centroid}, in the more general setting of rearrangement-invariant Banach function spaces; see Proposition~\ref{Eparallel} and Remark~\ref{rem121}.

\begin{rem}\label{rem1}
{\em (i) The first alternative proof of Proposition~\ref{prop1}
suggests the following more general observation concerning $L^p$ zonoids. Let $p\ge1$, let $\nu$ be a Borel probability measure on $\R^n$ with finite $p$th moment, and let $\beta:\R^n\to\R$ be
measurable with $\beta\in L^p(\R^n, \nu)$. For $t\in I$ and $v\in S^{n-1}$, let $T_t(x)=x+t\beta(x)v$ and let $\nu_t$ be the pushforward of $\nu$ under $T_t$. Then the $L^p$ zonoids $(Z_p(\nu_t))_{t\in I}$ form a shadow system along $v$. Indeed, let
$\widehat{\nu}$ be the pushforward of $\nu$ under the map $x\mapsto(x,\beta(x))$ from $\R^n$ to $\R^{n+1}$. The assumptions on $\nu$ and $\beta$ ensure that both $\nu_t$ and $\widehat{\nu}$ have
finite $p$th moments. Let $Z=Z_p(\widehat{\nu})$. Then
$$
h_Z(u,t(u\cdot v))^p
=\int_{\R^n}|u\cdot x+t(u\cdot v)\beta(x)|^p\,d\nu(x)
=h_{Z_p(\nu_t)}(u)^p
$$
for $u\in S^{n-1}$, so $Z_p(\nu_t)=\pi_{t,v}Z$, $t\in I$.
Note that neither $\nu$ nor $\nu_t$ need be even.

(ii) For a standard shadow system $(K_t)$ of a convex body $K$ along $v$ with measurable speed function $\beta$, take $\nu$ to be normalized Lebesgue measure on $K$ in (i) (setting $\beta=0$ outside $K$). This yields a shadow system $(L_t)$, where
$$
 h_{L_t}(u)^p=\frac{1}{V(K)}
 \int_K|u\cdot y+t(u\cdot v)\beta(y)|^p\,dy,
 \quad u\in S^{n-1}.
$$
The identification of $L_t$ with $\Gamma_p(K_t)$ for parallel chord
movements in the first alternative proof of Proposition~\ref{prop1}
uses the measure-preserving property in Lemma~\ref{lem1}, which
constancy of $V(K_t)$ alone does not imply.
For comparison, we also define the {\em unnormalized}
$L^p$-centroid body $\overline{\Gamma_p(K)}$ of $K$ by
\begin{equation}\label{1117a}
 h_{\overline{\Gamma_p(K)}}(u)^p
 =\int_K|u\cdot x|^p\,dx,\qquad u\in S^{n-1}.
\end{equation}
As Proposition~\ref{prop6} shows, neither family of centroid bodies need form a shadow system, even if $V(K_t)$ is constant.
\qed}
\end{rem}

The following result shows that neither of the two requirements in \eqref{3}---that the speed function be constant on chords parallel to $v$ and that the convex hull operation have no effect---can be omitted from the hypotheses of Proposition~\ref{prop1}.

\begin{prop}\label{prop6}
There exists a standard shadow system $(K_t)$ in $\R^2$ along a direction $v$ such that, for every $p\ge 1$, neither $(\Gamma_p(K_t))$ nor $(\overline{\Gamma_p(K_t)})$ is a shadow system along $v$. This remains true even if $V(K_t)$ is constant and the convex hull operation in \eqref{1} has no effect. There is also such an example for which the speed function is constant on chords parallel to $v$, but the convex hull operation in \eqref{1} has an effect.
\end{prop}

\begin{proof}
We first give an example with constant volume and with no
effect from taking the convex hull. Let $K=[-1,1]\times[0,2]$, $v=e_1$, and let $t\in[-1/2,1/2]$.  In the standard coordinates
$(x,y)$ in $\R^2$, define a speed function by $\beta(x,y)=x(y-1)$. Then by \eqref{1},
$$
K_t=\{(x,y): -1-t(y-1)\le x\le 1+t(y-1), ~~0\le y\le2\},
$$
a trapezoid with vertices $(\pm (1-t),0)$, $(\pm(1+t),2)$ and volume $V(K_t)=4$ constant in $t$. For every $p\ge1$, using \eqref{pcentroid} with $u=e_2$, we obtain
\begin{eqnarray*}
h_{\Gamma_p(K_t)}(e_2)^p
=\frac{1}{4}\int_0^2\int_{-1-t(y-1)}^{1+t(y-1)}
y^p\,dx\,dy=\frac{2^p}{p+1}+\frac{2^p p}{(p+1)(p+2)}\,t.
\end{eqnarray*}
But since $e_2\cdot e_1=0$, \eqref{eq9} shows that the support function at $e_2$ of any shadow system along $e_1$ must be independent of $t$. Consequently, $(\Gamma_p(K_t))$ is not a shadow system along $e_1$. Because $V(K_t)=4$, the unnormalized $L^p$-centroid bodies $(\overline{\Gamma_p(K_t)})$ defined by \eqref{1117a} also do not form a shadow system along $e_1$.

For the second example, let $K=[-1,1]^2$, let $v=e_1$, and let $t\in[0,1]$. Define a speed function, constant on horizontal chords, by
$$
\beta(x,y)=\beta(y)=
\begin{cases}
1-2|y|&\text{if } |y|\le1/2,\\
0&\text{if } |y|>1/2.
\end{cases}
$$
Then
$$
K_t=\conv(K\cup\{(1+t,0)\})
=\{(x,y): -1\le x\le 1+t(1-|y|),~~-1\le y\le1\},
$$
and $V(K_t)=4+t$. Here the convex hull operation has an
effect whenever $t>0$. Indeed, the set of moving points
$$
A_t=\{(x+t\beta(y),y):(x,y)\in K\}
$$
contains $(1+t,0)$ and $(1,1)$, but not their midpoint $(1+t/2,1/2)$, since $\beta(1/2)=0$ and hence $A_t\cap\{y=1/2\}=[-1,1]\times\{1/2\}$. Thus $A_t$ is not convex.

Since
\begin{eqnarray*}
\int_{K_t}|e_2\cdot(x,y)|^p\,dx\,dy
=2\int_0^1 y^p(2+t(1-y))\,dy=\frac{4(p+2)+2t}{(p+1)(p+2)},
\end{eqnarray*}
it follows from \eqref{pcentroid} with $u=e_2$ again that
$$
h_{\Gamma_p(K_t)}(e_2)^p
=\frac{4(p+2)+2t}{(4+t)(p+1)(p+2)}.
$$
This is not constant, as it would be by \eqref{eq9} with $u=e_2$ and $v=e_1$.  Likewise,
$$
h_{\overline{\Gamma_p(K_t)}}(e_2)^p
=\frac{4(p+2)+2t}{(p+1)(p+2)}
$$
is not independent of $t$. This proves that neither family is a shadow system along $e_1$.
\end{proof}

Numerical evidence suggests that for the shadow systems $(K_t)$ in the previous proposition, it is nonetheless true that $V(\Gamma_p(K_t))$ is convex in $t$. The latter, if true for every shadow system $(K_t)$, would suffice to derive the $L^p$-Busemann--Petty centroid inequality, but the following result shows that it is not true in general for standard shadow systems.

\begin{prop}\label{prop7}
There exists a standard shadow system $(K_t)$ along a direction $v$
such that for all $p\ge 1$, $V(\Gamma_p(K_t))$ is not a convex function of $t$.
\end{prop}

\begin{proof}
In $\mathbb R^2$, we shall take $K=K_0=[1,3]\times[-1,1]$, $v=e_1$,
$I=[0,2]$, and $\beta(x,y)=\beta(x)=-(x-1)(x-2)$ for $(x,y)\in\mathbb R^2$.
By \eqref{1}, $K_t$ is of the form
$K_t=[a(t),b(t)]\times[-1,1]$. Since
$$
f_t(x)=x+t\beta(x)=-tx^2+(1+3t)x-2t
$$
is concave on $[1,3]$, we have
$$
a(t)=\min\{f_t(1),f_t(3)\}=
\begin{cases}
1 & \text{if }0\le t\le1,\\
3-2t & \text{if }1\le t\le2.
\end{cases}
$$
Clearly $b(0)=3$. For $t>0$, the vertex of the parabola $f_t$ occurs at $x=x_t=(1+3t)/(2t)$, which lies in $[1,3]$ if and only if
$t\in[1/3,2]$. Thus for $t\in[0,1/3]$, the maximum of $f_t(x)$
is attained when $x=3$, giving $b(t)=3-2t$. In $[1/3,2]$,
we have $b(t)=f_t(x_t)=(t^2+6t+1)/(4t)$. Hence
$$
b(t)=
\begin{cases}
3-2t & \text{if }0\le t\le1/3,\\
\dfrac32+\dfrac14\left(t+\dfrac1t\right)
& \text{if }1/3\le t\le2.
\end{cases}
$$
In particular,
\begin{equation}\label{eq:kinks}
a(1)=1,~\quad b(1)=2,~\quad
a'(1-)=0,~\quad a'(1+)=-2,~\quad b'(1)=0.
\end{equation}

Consider $K_t=[a,b]\times[-1,1]=K_{a,b}$ as a set function of $a$ and $b$, where $a=a(t)$ and $b=b(t)$. We claim that for $0<a<b$,
\begin{equation}\label{eq:positive}
\frac{\partial V(\Gamma_p(K_{a,b}))}{\partial a}(a,b)>0.
\end{equation}
To see this, note that by \eqref{pcentroid},
\begin{equation}\label{1115b}
h_{\Gamma_p(K_{a,b})}(u)^p
=\frac1{b-a}\int_a^bF_u(x)\,dx,
\end{equation}
where for $u=(u_1,u_2)\in S^1$,
$$
F_u(x)=\frac12\int_{-1}^1|u_1x+u_2y|^p\,dy,
\qquad x>0.
$$
We claim that if $u_1\neq 0$, then $F_u$ is strictly increasing on $(0,\infty)$.  Indeed, when $u_1u_2\neq 0$, substituting $z=u_1x+u_2y$, accounting for the orientation of the limits, and using the evenness of $|z|^p$, we obtain
$$
F_u(x)=\frac{1}{2|u_2|}\int_{u_1x-|u_2|}^{u_1x+|u_2|}|z|^p\,dz=
\frac{1}{2|u_2|}\int_{|u_1|x-|u_2|}^{|u_1|x+|u_2|}|z|^p\,dz.
$$
The fundamental theorem of calculus and the chain rule yield
$$
F_u^{\,\prime}(x)=\frac{|u_1|}{2|u_2|}\left((|u_1|x+|u_2|)^p
-||u_1|x-|u_2||^p\right).
$$
This is strictly positive when $u_1u_2\neq 0$ and $x>0$.  If $u_2=0$, then $u_1=\pm 1$, so for $x>0$, we have $F_u(x)=x^p$ is strictly increasing.  This proves the claim.

Consequently,
\begin{equation}\label{1115a}
\frac{\partial}{\partial a}h_{\Gamma_p(K_{a,b})}(u)^p
=\frac1{b-a}\left(\frac1{b-a}\int_a^bF_u(x)\,dx-F_u(a)\right)>0
~\quad (u_1\ne0).
\end{equation}
Since $h_{\Gamma_p(K_{a,b})}>0$, \eqref{1115a} and the chain rule show that its derivative with respect to $a$ is strictly positive when $u_1\ne 0$. When $u_1=0$, we have $u_2=\pm 1$, so $F_u(x)=1/(p+1)$ for all $x>0$ and hence $h_{\Gamma_p(K_{a,b})}=(p+1)^{-1/p}$. Thus
\begin{equation}\label{eq:supportderivative}
\frac{\partial}{\partial a}h_{\Gamma_p(K_{a,b})}(u)>0
\quad(u_1\ne0),\qquad
\frac{\partial}{\partial a}h_{\Gamma_p(K_{a,b})}(u)=0
\quad(u_1=0).
\end{equation}
For every compact interval $I_0\subset (0,\infty)$, the function
$(u,x,y)\mapsto |u_1x+u_2y|^p$ is uniformly continuous on $S^1\times I_0\times[-1,1]$.  It follows easily that $F_u(x)$ is jointly continuous in $(u,x)$.  From this, \eqref{1115b}, and the fact that $h_{\Gamma_p(K_{a,b})}$ is positive and continuous, we conclude that the derivative in \eqref{1115a} is jointly continuous in $(a,u)$.

Suppose that $(L_s)$ is a family of planar convex bodies whose support functions are differentiable with respect to $s$ in the uniform norm on $C(S^1)$.  We claim that
\begin{equation}\label{eq:firstvariation}
\frac{d}{ds}V(L_s)
=\int_{S^1}\frac{\partial h_{L_s}(u)}{\partial s}
\,dS(L_s,u),
\end{equation}
where $S(L_s,\cdot)$ denotes the surface area measure of $L_s$ (see Section~\ref{basics}). To see this, recall that by \cite[(5.11), p.~277]{S}, we have
$$
\int_{S^1}h_L(u)\,dS(M,u)
=\int_{S^1}h_M(u)\,dS(L,u)
$$
for any planar convex bodies $L$ and $M$.  Combining this with $L=L_s$ and $M=L_{s+\ee}$ and the volume formula \cite[(5.3), p.~276]{S}
$V(L)=\frac12\int_{S^1}h_L(u)\,dS(L,u)$, with $L=L_s$ and $L=L_{s+\ee}$, gives
$$
\frac{V(L_{s+\ee})-V(L_s)}{\ee}
=\frac12\int_{S^1}\frac{h_{L_{s+\ee}}(u)-h_{L_s}(u)}{\ee}
\left(dS(L_{s+\ee},u)+dS(L_s,u)\right)
$$
for $\ee\ne 0$.
Taking the limit as $\ee\to 0$ and using the weak convergence of surface area measures (a consequence of \cite[Theorem~4.2.1]{S})
proves \eqref{eq:firstvariation}.

We want to apply \eqref{eq:firstvariation} with $s=a$ and with $L_a=\Gamma_p(K_{a,b})$ regarded as a set function of $a$ and $b$ with the latter fixed.  To see that this is valid, recall that $F_u(x)$ is jointly continuous in $(u,x)$. Then \eqref{1115a} implies that $(\partial/\partial a)(h_{\Gamma_p(K_{a,b})}(u)^p)$ is jointly continuous in $(a,u)$. This, \eqref{1115a}, and an application of the chain rule show that $(\partial/\partial a)(h_{\Gamma_p(K_{a,b})}(u))$ is jointly continuous in $(a,u)$. Writing the latter derivative as $\varphi(a,u)$, we obtain
$$
\left\|
\frac{h_{\Gamma_p(K_{a+\ee,b})}(\cdot)-h_{\Gamma_p(K_{a,b})}(\cdot)}{\ee}
-\varphi(a,\cdot)
\right\|_\infty
\leq
\sup_{\substack{|r-a|\leq|\ee|\\u\in S^1}}
|\varphi(r,u)-\varphi(a,u)|
\to 0
$$
as $\ee\to 0$, by uniform continuity on compact sets. Thus $a\mapsto h_{\Gamma_p(K_{a,b})}$ is differentiable in the uniform norm on $C(S^1)$, as required for \eqref{eq:firstvariation}.

Apply \eqref{eq:firstvariation} with $s=a$ and
$L_s=\Gamma_p(K_{a,b})$, with $b$ fixed. By \eqref{eq:supportderivative}, the integrand is nonnegative and
strictly positive whenever $u_1\ne0$.  If $u_1=0$, then $u_2=\pm 1$, but since $\Gamma_pK_{a,b}$ has nonempty interior, its surface area
measure cannot be supported on $\{(0,1),(0,-1)\}$. By \eqref{eq:supportderivative}, the integrand in \eqref{eq:firstvariation} is nonnegative everywhere and strictly positive outside these two directions. Consequently, the integral is strictly positive, proving \eqref{eq:positive}.

Differentiating \eqref{1115b} with respect to $b$, we obtain
$$
\frac{\partial}{\partial b}h_{\Gamma_p(K_{a,b})}(u)^p
=\frac{1}{b-a}\left(
F_u(b)-\frac{1}{b-a}\int_a^b F_u(x)\,dx
\right).
$$
Since $F_u(x)$ is jointly continuous in $(u,x)$, this and \eqref{1115a} show that both partial derivatives of
$h_{\Gamma_p(K_{a,b})}(u)^p$ are jointly continuous in
$(a,b,u)$ for $0<a<b$ and $u\in S^1$. Since $h_{\Gamma_p(K_{a,b})}(u)>0$, the same is true of the partial derivatives of $h_{\Gamma_p(K_{a,b})}(u)$. As above, these partial derivatives exist in the uniform norm on $C(S^1)$. Applying \eqref{eq:firstvariation} and using the weak continuity of surface area measures, we conclude that $V(\Gamma_p(K_{a,b}))$ is continuously differentiable in $(a,b)$ for $0<a<b$.  Finally, \eqref{eq:kinks} and the chain rule for one-sided derivatives give
$$
\left.\frac{d}{dt}V(\Gamma_p(K_t))\right|_{t=1-}=0,
~\quad
\left.\frac{d}{dt}V(\Gamma_p(K_t))\right|_{t=1+}
=-2\frac{\partial V(\Gamma_p(K_{a,b}))}{\partial a}(1,2)<0.
$$
A convex function cannot have a downward jump in its derivative.
Therefore $V(\Gamma_p(K_t))$ is not a convex function of $t$.
\end{proof}

\section{The Rogers--Shephard inequality for $M$-difference bodies}\label{M-difference}

Throughout this section, let $M$ be a $1$-unconditional convex body in $\R^2$, symmetric with respect to the line $y=x$, with $h_M(1,0)=1$.  For $K\in\cK^n$ containing the origin, define its
{\em $M$-difference body} by $\Delta_M K=K\oplus_M(-K)$.  In view of \eqref{Msupp}, $\Delta_M K$ is $o$-symmetric and $\Delta_M$ is linearly covariant.

Writing $b=h_M(1,1)$, we have $h_M(s,t)\ge(b/2)(s+t)$ for $s,t\ge0$, by symmetry and convexity. Hence, by \eqref{Msupp} and the
Brunn--Minkowski inequality \cite{Gar02},
$$
V(\Delta_M K)\ge(b/2)^n V(K-K)\ge b^n V(K).
$$
This lower bound is sharp, since $\Delta_M K=bK$ when $K=-K$.

For positive integers $k,l$, define
\begin{equation}\label{MRS-coeff}
 c_{k,l}(M)=kl\int_{M_+}s^{k-1}t^{l-1}\,ds\,dt,
\end{equation}
and set $c_{k,0}(M)=c_{0,k}(M)=1$ for $k\ge1$. Since $\conv\{o,e_1,e_2\}\subset M_+\subset[0,1]^2$, all these coefficients are positive. By symmetry, $c_{k,l}(M)=c_{l,k}(M)$. Recall from Section~\ref{basics} that the mixed volume of $k$ copies of $K$ and $n-k$ copies of $L$ is denoted by $V(K,k; L,n-k)$.

We need the following lemma.

\begin{lem}\label{MRS-lemma}
If $K$ and $L$ are convex bodies in $\R^n$ containing the origin, then
\begin{equation}\label{MRS-mixed}
V(K\oplus_M L)\le\sum_{k=0}^n\binom nk c_{k,n-k}(M)V(K,k; L,n-k).
\end{equation}
If $M\ne[-1,1]^2$ and $K\cap L\ne\{o\}$, the inequality is strict.
\end{lem}

\begin{proof}
Let $m(s)=\max\{t:(s,t)\in M_+\}$, $0\le s\le1$. The $1$-unconditionality and normalization of $M$ imply that $M_+=\{(s,t):0\le s\le1,\ 0\le t\le m(s)\}$ and that $m$ is nonincreasing with $m(0)=1$. Also, the convexity and compactness of $M$ imply that $m$ is concave and upper semicontinuous, and hence continuous on $[0,1]$.

For $N\ge2$, let $s_i=i/N$, $i=0,\dots,N$, and let $t_i=m(s_{i-1})$ and $A_i=s_iK+t_iL$, $i=1,\dots,N$. The rectangles $[0,s_i]\times[0,t_i]$ cover $M_+$, and since $o\in K\cap L$, the set $sK+tL$ is increasing with respect to each of the parameters $s,t$. Therefore, by the definition of $M$-addition,
$$
K\oplus_M L=\textstyle\bigcup_{(s,t)\in M_+}(sK+tL)\subset\bigcup_{i=1}^N A_i.
$$
For $i=2,\dots,N$, set $B_i=s_{i-1}K+t_iL$. Since $s_{i-1}\le s_i$ and $t_i\le t_{i-1}$, we have $B_i\subset A_{i-1}\cap A_i$ and hence $B_i\subset\cup_{j=1}^{i-1}A_j$.  Consequently,
\begin{align}\label{eq1210}
V(K\oplus_M L)&\le V(A_1)+\sum_{i=2}^N V\left(A_i\setminus\textstyle\bigcup_{j=1}^{i-1}A_j\right)\nonumber\\
&\le V(A_1)+\sum_{i=2}^N\left(V(A_i)-V(B_i)\right)
=V(L)+\sum_{i=1}^N\left(F(s_i,t_i)-F(s_{i-1},t_i)\right),
\end{align}
where $F(s,t)=V(sK+tL)$ for $s,t\ge0$, and we used $F(s_0,t_1)=F(0,1)=V(L)$. By the mixed-volume expansion (see \cite[(5.28), p.~284]{S}),
\begin{equation}\label{MRS-expansion}
F(s,t)=\sum_{k=0}^n\binom nk s^k t^{n-k}V(K,k;L,n-k).
\end{equation}
Since $m$ is uniformly continuous on $[0,1]$ and $\partial F/\partial s$ is uniformly continuous on $[0,1]^2$, the last sum in \eqref{eq1210}, whose $i$th term is $\int_{s_{i-1}}^{s_i}(\partial F/\partial s)(s,t_i)\,ds$, converges as $N\to\infty$ and yields
\begin{equation}\label{MRS-integral}
V(K\oplus_M L)\le V(L)+\int_0^1\frac{\partial F}{\partial s}(s,m(s))\,ds.
\end{equation}
Inserting \eqref{MRS-expansion} into \eqref{MRS-integral}, and noting that by Fubini's theorem,
$$
c_{k,n-k}(M)=k(n-k)\int_{M_+}s^{k-1}t^{n-k-1}\,ds\,dt
=k\int_0^1s^{k-1}m(s)^{n-k}\,ds
$$
for $1\le k\le n-1$, we obtain \eqref{MRS-mixed}; the terms with $k=0$ and $k=n$ are $V(L)$ and $V(K)$, respectively.

For the second assertion, suppose that $o\neq x\in K\cap L$. Then $[o,x]\subset K\cap L$. For $i=2,\dots,N$, let $\delta_i=\min\{1/N,t_{i-1}-t_i\}$. Since
$$
A_i=B_i+(s_i-s_{i-1})K,~\quad A_{i-1}=B_i+(t_{i-1}-t_i)L,
$$
we obtain $B_i+\delta_i [o,x]\subset A_{i-1}\cap A_i$. Using this stronger estimate instead of $B_i\subset A_{i-1}\cap A_i$ in the argument above leading to \eqref{eq1210}, and noting that the Cavalieri principle, applied to chords parallel to $x$, yields
$$
V(B_i+\delta_i [o,x])-V(B_i)=\delta_i\|x\|\mathcal H^{n-1}(B_i|x^\perp),
$$
we obtain the improved estimate
\begin{equation}\label{1210b}
V(K\oplus_M L)\le V(L)+\sum_{i=1}^N
\left(F(s_i,t_i)-F(s_{i-1},t_i)\right)
-\sum_{i=2}^N\delta_i\|x\|
\mathcal H^{n-1}(B_i|x^\perp).
\end{equation}

If $M\ne[-1,1]^2$, then $m$ is not constant. By continuity, we can choose $0<a<r<R<1$ with $m(a)>m(r)$, and by concavity, for $r\le s<t\le R$,
\begin{equation}\label{1210a}
m(s)-m(t)\ge c(t-s),~\quad\text{where }c=\frac{m(a)-m(r)}{r-a}>0.
\end{equation}
Let $I_N$ be the set of indices $i\in\{2,\dots,N\}$ such that $s_{i-2},s_{i-1}\in[r,R]$. By \eqref{1210a}, for $i\in I_N$, we have
$$
t_{i-1}-t_i=m(s_{i-2})-m(s_{i-1})\ge c/N,
$$
so $\delta_i\ge\min\{1,c\}/N$. Moreover, $B_i\supset s_{i-1}K\supset rK$, and hence
$$
\delta_i\|x\|\mathcal H^{n-1}(B_i|x^\perp)
\ge C/N,
$$
where
$$
C=\min\{1,c\}\|x\|r^{n-1}
\mathcal H^{n-1}(K|x^\perp)>0.
$$
Since $s_i=i/N$, for sufficiently large $N$ we have
$|I_N|=\lfloor NR\rfloor-\lceil Nr\rceil$, and therefore $|I_N|/N\to R-r$ as $N\to\infty$. Consequently,
$$
\liminf_{N\to\infty}\sum_{i=2}^N
\delta_i\|x\|\mathcal H^{n-1}(B_i|x^\perp)
\ge\lim_{N\to\infty}\frac{C|I_N|}{N}
=C(R-r)>0.
$$
Letting $N\to\infty$ in \eqref{1210b}, we get
$$
V(K\oplus_M L)\le V(L)+
\int_0^1\frac{\partial F}{\partial s}(s,m(s))\,ds
-C(R-r),
$$
proving that the inequality in \eqref{MRS-integral} and hence
in \eqref{MRS-mixed} is strict.
\end{proof}

\begin{thm}\label{MRS-thm}
If $K$ is a convex body in $\R^n$ containing the origin, then
\begin{equation}\label{MRS}
 V(\Delta_M K)\le V(K)\sum_{k=0}^n\binom nk^2 c_{k,n-k}(M),
\end{equation}
where $c_{k,n-k}(M)$ is defined by \eqref{MRS-coeff} and the convention following it. If $M\ne[-1,1]^2$, equality holds if and only if $K$ is a simplex with a vertex at the origin. If $M=[-1,1]^2$, equality holds if and only if $K$ is a simplex.
\end{thm}

\begin{proof}
From \eqref{MRS-mixed} with $L=-K$ and the recently proved Godbersen inequality \cite[Theorem~1.1]{KoMo},
$$
V(K,k;-K,n-k)\le\binom nk V(K),~\quad k=0,\dots,n,
$$
we immediately obtain \eqref{MRS}.

To prove the equality conditions, let $T=[o,e_1,\dots,e_n]$, and for $x=(x_1,\dots,x_n)\in\R^n$ set $s(x)=\sum_{i=1}^n(x_i)_+$ and $t(x)=\sum_{i=1}^n(x_i)_-$, where $r_+=\max\{r,0\}$ and $r_-=\max\{-r,0\}$. We claim that
\begin{equation}\label{MRS-simplex}
\Delta_M T=\{x\in\R^n:(s(x),t(x))\in M_+\}.
\end{equation}
Indeed, if $x=ay-bz$, where $y,z\in T$ and $(a,b)\in M_+$, then $(x_i)_+\le ay_i$ and $(x_i)_-\le bz_i$ for each $i$. Since the sums of the coordinates of $y$ and $z$ are at most one, we have $s(x)\le a$ and $t(x)\le b$, and hence $(s(x),t(x))\in[0,a]\times[0,b]\subset M_+$, where the last inclusion follows from the
$1$-unconditionality and convexity of $M$. Conversely, if $(s(x),t(x))\in M_+$, choose $y_i=(x_i)_+/s(x)$ and $z_i=(x_i)_-/t(x)$, taking $y=o$ or $z=o$ if the corresponding denominator vanishes. Then $y,z\in T$ and $x=s(x)y-t(x)z\in\Delta_M T$.

Fix a coordinate orthant having $k$ nonnegative and $l=n-k$ nonpositive coordinates, with $k,l\ge1$. The set of $k$ nonnegative coordinates whose sum is at most $s$ has $k$-dimensional volume $s^k/k!$. Hence, by Fubini's theorem, the pushforward of Lebesgue
measure on the orthant under the map
$x\mapsto(s(x),t(x))$ has density
$s^{k-1}t^{l-1}/((k-1)!(l-1)!)$ on $[0,\infty)^2$.
By \eqref{MRS-simplex}, the volume of the intersection
of $\Delta_M T$ with the orthant is therefore
$$
\int_{M_+}\frac{s^{k-1}t^{l-1}}{(k-1)!\,(l-1)!}\,ds\,dt
=\frac{c_{k,l}(M)}{k!\,l!}.
$$
The same formula holds for the two orthants with $k=0$ or $l=0$, since their intersections with $\Delta_M T$ are $-T$ and $T$, respectively. There are $\binom nk$ orthants with $k$ nonnegative coordinates, and distinct orthants intersect only in sets of volume zero. Summing the volumes and recalling that $V(T)=1/n!$, we obtain
$$
V(\Delta_M T)=\sum_{k=0}^n\binom nk\frac{c_{k,n-k}(M)}{k!\,(n-k)!}
=V(T)\sum_{k=0}^n\binom nk^2c_{k,n-k}(M).
$$
By linear covariance, equality holds in \eqref{MRS} whenever $K$ is a simplex with a vertex at the origin.

Suppose now that equality holds in \eqref{MRS}. Since all the coefficients $c_{k,n-k}(M)$ are positive, equality must hold in each of the Godbersen inequalities used above. In particular,
$$
V(K-K)=\sum_{k=0}^n\binom nk V(K,k;-K,n-k)
=V(K)\sum_{k=0}^n\binom nk^2=\binom{2n}{n}V(K).
$$
Here the first equality is the mixed-volume expansion and the last is Vandermonde's identity. By the equality condition in the classical Rogers--Shephard inequality \cite{RS2}, \cite[Theorem~10.1.4]{S}, $K$ is a simplex. If $M\ne[-1,1]^2$, the strictness assertion in Lemma~\ref{MRS-lemma} also implies that $K\cap(-K)=\{o\}$. If the origin were not an extreme point of $K$, it would lie in the relative interior of a nondegenerate line segment in $K$, so $K\cap(-K)$ would contain a nondegenerate $o$-symmetric line segment. Thus the origin must be a vertex of $K$. Finally, when $M=[-1,1]^2$, all the coefficients $c_{k,n-k}(M)$ are one and $\Delta_M K=K-K$, so the assertion follows directly from the classical Rogers--Shephard inequality.
\end{proof}

\begin{rem}\label{MRS-rem}
{\em (i) When $n=2$, since $c_{1,1}(M)=V(M)/4$, \eqref{MRS} takes the particularly simple form
$$
V(\Delta_M K)\le(2+V(M))V(K).
$$
This includes the planar $L^p$ and Orlicz Rogers--Shephard inequalities in \cite{BC} and \cite{CXY}, respectively.

(ii) For $1<p<\infty$, taking $M=B_q^2$ yields the $L^p$-difference body $K+_p(-K)$, where $1/p+1/q=1$. For $k,l\ge1$, from \eqref{MRS-coeff} we obtain
\begin{align*}
c_{k,l}(B_q^2)=k\int_0^1s^{k-1}(1-s^q)^{l/q}\,ds
=\frac{k}{q}\int_0^1r^{k/q-1}(1-r)^{l/q}\,dr
=\frac{\Gamma(1+k/q)\Gamma(1+l/q)}{\Gamma(1+(k+l)/q)},
\end{align*}
where we substituted $r=s^q$ and used \eqref{eq:beta}. The last expression is also valid for $k=0$ or $l=0$. Therefore \eqref{MRS} is precisely the $L^p$-Rogers--Shephard inequality of Kotrbat\'y and Mouamine \cite[Theorem~1.2]{KoMo}. For $p=\infty$, the same computation with $q=1$ yields $c_{k,n-k}(B_1^2)=1/\binom nk$, so \eqref{MRS} becomes the sharp inequality $V(\conv(K\cup(-K)))\le2^nV(K)$, also due to Rogers and Shephard (see \cite[(1.2), p.~2575]{BC}). For $p=1$, we obtain the classical Rogers--Shephard inequality by taking $M=B_\infty^2$.

(iii) By Section~\ref{additions}, Theorem~\ref{MRS-thm} also provides sharp Orlicz and Orlicz--Lorentz Rogers--Shephard inequalities for normalized symmetric additions, with equality conditions. For an Orlicz--Lorentz sequence norm $N$, take $M$ to be the polar of the unit ball of $N/N(1,0)$. \qed}
\end{rem}

\section{The law-invariant Busemann--Petty centroid inequality}\label{general-centroid}

Let $(X,\mu)$ be a $\sigma$-finite measure space, let
$\mathcal E(X,\mu)$ be a Banach function space on $(X,\mu)$, and
let $F:X\to\R^n$ be a measurable map such that the function $x\mapsto F(x)\cdot z$ belongs to $\mathcal E(X,\mu)$ for each $z\in\R^n$. Define the {\em $\mathcal E$-centroid set} $\Gamma_{\mathcal E}F$ of $F$ by
\begin{equation}\label{Ecentroidmap}
 h_{\Gamma_{\mathcal E}F}(z)
 =\left\|x\mapsto F(x)\cdot z\right\|_{\mathcal E(X,\,\mu)},
 \quad z\in\R^n.
\end{equation}
The properties of a norm show that the right-hand side is a finite
sublinear even function, and hence the support function of an
$o$-symmetric member of ${\cK}^n$. Since $h_{[-F(x),F(x)]}(z)=|F(x)\cdot z|$, the ideal property (ii) in Section~\ref{Banach} shows that \eqref{Ecentroidmap} is the special
case of \eqref{eq7} obtained by taking the constant shadow systems
$K(x)_t=[-F(x),F(x)]$, $t\in I$, for $x\in X$. Indeed, the corresponding auxiliary sets in $\R^{n+1}$ are the segments
$[(-F(x),0),(F(x),0)]$, whose support functions at $(w,s)$ are $|F(x)\cdot w|$, which belong to $\mathcal E(X,\mu)$ as functions of $x$. When $\Gamma_{\mathcal E}F$ has nonempty interior we call it an {\em $\mathcal E$-centroid body}. This is the case if and only if there is no proper subspace of $\R^n$ containing $F(x)$ for almost all $x\in X$. In particular, if $K$ is a convex body equipped with normalized Lebesgue measure $\mu_K$, the identity map on $K$ defines an $\mathcal E$-centroid body whenever the function
$x\mapsto x\cdot z$ belongs to $\mathcal E(K,\mu_K)$ for each $z\in\R^n$.  The latter applies to the $L^p$-centroid body $\Gamma_p K$, $p\ge 1$, obtained by taking $\mathcal E(K,\mu_K)=L^p(K,\mu_K)$.

\begin{lem}\label{Eshadow}
Let $\mathcal E(X,\mu)$ and $F$ be as above, let
$\beta\in\mathcal E(X,\mu)$, and let $v\in S^{n-1}$. For $t\in I$,
let $F_t(x)=F(x)+t\beta(x)v$. Then
$(\Gamma_{\mathcal E}(F_t))_{t\in I}$ is a shadow system along $v$.
\end{lem}

\begin{proof}
Define $Z\in{\cK}^{n+1}$ by
\begin{equation}\label{5}
 h_Z(w,s)=\left\|x\mapsto w\cdot F(x)+s\beta(x)
 \right\|_{\mathcal E(X,\,\mu)},\quad (w,s)\in\R^n\times\R.
\end{equation}
That $h_Z$ is a support function follows from the properties of the
norm. Let $\pi_{t,v}:\R^{n+1}\to e_{n+1}^\perp\cong\R^n$ be the
projection along $e_{n+1}-tv$.  By writing
$$(x,s)=(x+stv,0)+s(e_{n+1}-tv),$$
we see that $\pi_{t,v}(x,s)=x+stv$. Now $h_{\pi_{t,v}Z}(u)=h_Z(\pi_{t,v}^Tu)$, for $u\in S^{n-1}$, where $\pi_{t,v}^T$ is the transpose of $\pi_{t,v}$. (Since $\pi_{t,v}$ is linear, this follows from the definition of a support function.) Since
$$\pi_{t,v}(x,s)\cdot u=x\cdot u+st(v\cdot u)=(x,s)\cdot(u,t(u\cdot v)),$$
we have $\pi_{t,v}^Tu=(u,t(u\cdot v))$.  Therefore
\begin{align*}
 h_{\pi_{t,v}Z}(u)&=h_Z(u,t(u\cdot v))=\left\|x\mapsto u\cdot(F(x)+t\beta(x)v)\right\|_{\mathcal E(X,\,\mu)}
 =h_{\Gamma_{\mathcal E}(F_t)}(u).
\end{align*}
Consequently $\Gamma_{\mathcal E}(F_t)=\pi_{t,v}Z$ for each $t\in I$, proving the result.
\end{proof}

Lemma~\ref{Eshadow} also follows from Proposition~\ref{prop2},
by taking $K(x)_t=[-F_t(x),F_t(x)]$. The auxiliary set in $\R^{n+1}$ corresponding to the shadow system $(K(x)_t)$ is the $o$-symmetric line segment $[(-F(x),-\beta(x)), (F(x),\beta(x))]$, whose support function at $(w,s)$ is $|w\cdot F(x)+s\beta(x)|$, a member of $\mathcal E(X,\mu)$ as a function of $x$. The direct proof above will be useful later.

Now suppose that $\mathcal E_0=\mathcal E((0,1),\mathcal H^1)$ is a rearrangement-invariant Banach function space, as in Section~\ref{Banach}. For each convex body $K$ in $\R^n$, let $\mu_K$ be normalized Lebesgue measure on $K$ and let $\mathcal E_0(K,\,\mu_K)$ denote the Banach function space induced by $\mathcal E_0$, consisting of the measurable functions $f$ on $K$ such that $f^*\in\mathcal E_0$, with norm
\begin{equation}\label{1129a}
 \|f\|_{\mathcal E_0(K,\,\mu_K)}
 =\|f^*\|_{\mathcal E_0},
\end{equation}
where $f^*$ is the decreasing rearrangement of $|f|$ with respect to $\mu_K$ (cf.~\eqref{fstar}). That $\mathcal E_0(K,\mu_K)$ is a Banach function space follows from the measure-space isomorphism modulo null sets between $(K,\mu_K)$ and $((0,1),\mathcal H^1)$. By \eqref{1126a}, every bounded measurable function on $K$ belongs to $\mathcal E_0(K,\mu_K)$.  The {\em law-invariant centroid body} of $K$ associated with $\mathcal E_0$, denoted by $\Gamma_{\mathcal E_0}K$, has support function defined by
\begin{equation}\label{EcentroidK}
 h_{\Gamma_{\mathcal E_0}K}(z)
 =\|x\mapsto x\cdot z\|_{\mathcal E_0(K,\,\mu_K)},
 ~\quad z\in\R^n.
\end{equation}
(The name reflects the fact that $h_{\Gamma_{\mathcal E_0}K}(z)$ depends only on the probability distribution (or law) of the scalar random variable $x\mapsto x\cdot z$, where $x$ is uniformly distributed on $K$.) Since $K$ has nonempty interior, this is indeed a convex body.  Again, the $L^p$-centroid bodies, $p\ge 1$, are a special case, obtained by taking $\mathcal E_0=L^p((0,1),\mathcal H^1)$, so that
$\mathcal E_0(K,\mu_K)=L^p(K,\mu_K)$.

\begin{lem}\label{lemA}
If $\phi$ is a nonsingular linear transformation, then
\begin{equation}\label{Ecovariance}
 \Gamma_{\mathcal E_0}(\phi K)=\phi\Gamma_{\mathcal E_0}K.
\end{equation}
\end{lem}

\begin{proof}
For each measurable subset $E$ of $K$, we have
$$
 \mu_{\phi K}(\phi E)=\frac{|\det \phi |\,\mathcal H^n(E)}
 {|\det \phi|\,V(K)}=\mu_K(E).
$$
Since $z\cdot \phi x=(\phi^Tz)\cdot x$, the functions $x\mapsto x\cdot z$ on $(\phi K,\mu_{\phi K})$ and $x\mapsto x\cdot (\phi^Tz)$ on $(K,\mu_K)$ have the same distribution function and hence the same decreasing rearrangement. Thus
\begin{align*}
 h_{\Gamma_{\mathcal E_0}(\phi K)}(z)
 =\left\|x\mapsto x\cdot z\right\|_
 {\mathcal E_0(\phi K,\,\mu_{\phi K})}
 =\left\|x\mapsto x\cdot (\phi^Tz)\right\|_
 {\mathcal E_0(K,\,\mu_K)}
 =h_{\Gamma_{\mathcal E_0}K}(\phi^Tz)
 =h_{\phi \Gamma_{\mathcal E_0}K}(z)
\end{align*}
for $z\in \R^n$, proving \eqref{Ecovariance}.
\end{proof}

\begin{prop}\label{Eparallel}
Let $\mathcal E_0$ be a rearrangement-invariant Banach function space. If $(K_t)_{t\in I}$ is a parallel chord movement of convex bodies in $\R^n$ along a direction $v\in S^{n-1}$, then $(\Gamma_{\mathcal E_0}(K_t))_{t\in I}$ is a shadow system along $v$.
\end{prop}

\begin{proof}
In the notation of \eqref{3}, let $T_t(x)=x+t\beta(x|v^\perp)v$, $x\in K$. Let $E\subset K_t$ be a Borel set. Applying Lemma~\ref{lem1} with $f=1_E$, we obtain
$$
 \mathcal H^n(E)=\int_{K_t} 1_E(x)\,dx
 =\int_K 1_E(T_t(y))\,dy
 =\mathcal H^n(T_t^{-1}(E)).
$$
Since $V(K_t)=V(K)$, it follows that $\mu_{K_t}(E)=\mu_K(T_t^{-1}(E))$, so $T_t$ carries $\mu_K$ to $\mu_{K_t}$.  Consequently, for each $r\ge 0$ and $z\in\R^n$,
$$
\mu_{K_t}(\{x\in K_t:|x\cdot z|>r\})=\mu_K(\{y\in K:|T_t(y)\cdot z|>r\}).
$$
Thus the functions $x\mapsto x\cdot z$ on $(K_t,\mu_{K_t})$ and $y\mapsto T_t(y)\cdot z$ on $(K,\mu_K)$ have the same decreasing rearrangement. Since the norms on these probability spaces are induced by the same rearrangement-invariant Banach function
space $\mathcal E_0$, it follows that
$$
h_{\Gamma_{\mathcal E_0}(K_t)}(z)
=\left\|x\mapsto x\cdot z\right\|_{\mathcal E_0(K_t,\,\mu_{K_t})}
=\left\|y\mapsto T_t(y)\cdot z\right\|_{\mathcal E_0(K,\,\mu_K)},~\quad z\in \R^n.
$$
Since $\beta$ is bounded and measurable on $K|v^\perp$, the function
$x\mapsto\beta(x|v^\perp)$ belongs to $\mathcal E_0(K,\mu_K)$.

The result now follows from Lemma~\ref{Eshadow}, with $(X,\mu)=(K,\mu_K)$, $F(x)=x$, and speed function $x\mapsto\beta(x|v^\perp)$. In fact, the proof of the lemma shows that $\Gamma_{\mathcal E_0}(K_t)=\pi_{t,v}Z$, where
\begin{equation}\label{EcentroidZ}
 h_Z(w,s)=\left\|x\mapsto w\cdot x+s\beta(x|v^\perp)
                \right\|_{\mathcal E_0(K,\,\mu_K)},
 \quad (w,s)\in\R^n\times\R.
\end{equation}
\end{proof}

\begin{rem}\label{rem121}
{\em (i) Taking $\mathcal E_0=L^p((0,1),\mathcal H^1)$, $1\le p<\infty$, in Proposition~\ref{Eparallel} and using the direct proof of Lemma~\ref{Eshadow} gives our second alternative proof of
Proposition~\ref{prop1}.  In this case, \eqref{EcentroidZ} is equivalent to
$$
h_Z(w,s)^p=\frac{1}{V(K)}
\int_K h_{[-(y,\beta(y)),(y,\beta(y))]}(w,s)^p\,dy,~\quad (w,s)\in \R^n\times \R,
$$
where $\beta$ on $K|v^\perp$ is identified with its extension to $K$ constant on chords parallel to $v$.  Equivalently, $Z=Z_p(\nu)$, where $\nu$ is the pushforward of $\mu_K$ under the map
$y\mapsto(y,\beta(y))=(y,\beta(y|v^\perp))$.

If $Y$ is a random vector uniformly distributed on $K$, then
$h_Z(w,s)^p=\mathbb E|w\cdot Y+s\beta(Y|v^\perp)|^p$, suggesting
a connection with lift zonoids, with the vector $(1,Y)$ replaced
by $(Y,\beta(Y|v^\perp))$; see \cite{KM} or
\cite[Note~11, pp.~205--206]{S}.

(ii) For $p=1$, $Z$ is also the Aumann integral
of the set-valued function $z\mapsto[-z,z]$ with
respect to the measure $\nu$ from (i). Indeed, by
\cite[Chapter~2, Theorems~1.22 and~1.24, pp.~157--158]{Mol05}, this integral is a compact convex set with support function
$$
 \int_{\R^{n+1}} h_{[-z,z]}(q)\,d\nu(z)
 =\int_{\R^{n+1}}|q\cdot z|\,d\nu(z)=h_Z(q)~\quad q\in \R^{n+1}.
$$\qed}
\end{rem}

\begin{lem}\label{Econtinuity}
Let $\mathcal E_0$ be a rearrangement-invariant Banach function space. Then $\Gamma_{\mathcal E_0}$ is continuous on the class of convex bodies in $\R^n$ with respect to the Hausdorff metric.
\end{lem}

\begin{proof}
Suppose that the convex bodies $K_i$ converge to a convex body $K$ in the Hausdorff metric. Fix $u\in S^{n-1}$ and let $f_i(x)=|u\cdot x|$ for $x\in K_i$ and $f(x)=|u\cdot x|$ for $x\in K$. Since $\mathcal H^n(K_i\mathbin{\triangle}K)\to0$ and $V(K_i)\to V(K)>0$, by \eqref{distf} we have
$$
 d_{f_i}(r)=
 \frac{\mathcal H^n(\{x\in K_i:|u\cdot x|>r\})}{V(K_i)}
 \longrightarrow
 \frac{\mathcal H^n(\{x\in K:|u\cdot x|>r\})}{V(K)}
 =d_f(r)
$$
uniformly for $r\ge0$.

Let $a$ and $b$ be the minimum and maximum of $f$ on $K$, respectively. The distribution function $d_f$ is continuous, since each level set of $f$ has zero $n$-dimensional measure, and strictly decreasing on $[a,b]$, since for $a\le r_1<r_2\le b$, the set
$\{x\in\inte K:r_1<f(x)<r_2\}$ is nonempty and open. Moreover, $d_f(a)=1$ and $d_f(b)=0$. Thus by \eqref{fstar}, $f^*$ coincides on $(0,1)$ with the inverse of the continuous strictly decreasing
bijection $d_f|_{[a,b]}:[a,b]\to[0,1]$. Consequently, $f^*$ extends continuously to $[0,1]$ by setting $f^*(0)=b$ and $f^*(1)=a$. Analogous statements hold for $f_i^*$, with $a$ and $b$ replaced by the minimum $a_i$ and maximum $b_i$ of $f_i$ on $K_i$.

We claim that $f_i^*\to f^*$ uniformly on $[0,1]$. Otherwise, passing to a subsequence, we can find $\ee>0$ and $s_i\in[0,1]$ such that $|f_i^*(s_i)-f^*(s_i)|\ge\ee$ for all $i$. Passing to a further subsequence, we may assume that $s_i\to s$ and $f_i^*(s_i)\to r_0$.
Since $a_i\to a$ and $b_i\to b$ by Hausdorff convergence, we have $r_0\in[a,b]$. By the uniform convergence of the distribution functions and the continuity of $d_f$,
$$
 s=\lim_{i\to\infty}d_{f_i}(f_i^*(s_i))=d_f(r_0).
$$
Hence $r_0=f^*(s)$, which, by the continuity of $f^*$, contradicts $|f_i^*(s_i)-f^*(s_i)|\ge\ee$.

By \eqref{1129a} and \eqref{EcentroidK}, we have
$h_{\Gamma_{\mathcal E_0}K}(u)=\|f^*\|_{\mathcal E_0}$
and similarly for $f_i$ and $K_i$. The reverse triangle inequality and \eqref{1126a} therefore yield
$$
 \left|h_{\Gamma_{\mathcal E_0}K_i}(u)
       -h_{\Gamma_{\mathcal E_0}K}(u)\right|
 \le \|f_i^*-f^*\|_{\mathcal E_0}
 \le \|1\|_{\mathcal E_0}\|f_i^*-f^*\|_\infty\to0.
$$
Since this holds for each $u\in S^{n-1}$, the proof is complete.
\end{proof}

\begin{prop}\label{LIBPCthm}
Let $\mathcal E_0$ be a rearrangement-invariant Banach function space on $(0,1)$. If $K$ is a convex body in $\R^n$, then
\begin{equation}\label{LIBPC}
 \frac{V(\Gamma_{\mathcal E_0}K)}{V(K)}
 \ge\frac{V(\Gamma_{\mathcal E_0}B^n)}{V(B^n)}.
\end{equation}
If the restriction of the norm of $\mathcal E_0$ to $L^\infty(0,1)$ is strictly convex, then equality holds if and only if $K$ is an $o$-symmetric ellipsoid.
\end{prop}

\begin{proof}
By Proposition~\ref{Eparallel} and the convexity of volume under
shadow systems \cite[Lemma~1]{RS}, applied to the parallel chord
movement \eqref{eq8} along $v\in S^{n-1}$, we have
\begin{equation}\label{ESteiner}
 V(\Gamma_{\mathcal E_0}(S_vK))\le
 \tfrac12\big(V(\Gamma_{\mathcal E_0}K)+V(\Gamma_{\mathcal E_0}(K^v))\big)=V(\Gamma_{\mathcal E_0}K),
\end{equation}
where $S_vK$ is the Steiner symmetral of $K$ in the direction $v$ and the equality follows from \eqref{Ecovariance}, since $K^v$
is the reflection of $K$ in $v^\perp$. Applying successive Steiner
symmetrizations in a suitable sequence of directions, we get a sequence of convex bodies of volume $V(K)$ converging in the Hausdorff metric to $rB^n$, where $r^n\kappa_n=V(K)$. By \eqref{ESteiner} and the continuity of $\Gamma_{\mathcal E_0}$ and
volume, we obtain
$$
 V(\Gamma_{\mathcal E_0}K)\ge V(\Gamma_{\mathcal E_0}(rB^n))
 =r^n V(\Gamma_{\mathcal E_0}B^n),
$$
where again the equality follows from \eqref{Ecovariance}. This proves \eqref{LIBPC}.

Suppose that the restriction of $\|\cdot\|_{\mathcal E_0}$ to $L^\infty(0,1)$ is strictly convex. In view of the measure-space isomorphism discussed after \eqref{1129a}, the restriction of $\|\cdot\|_{\mathcal E_0(K,\mu_K)}$ to $L^{\infty}(K,\mu_K)$ is
also strictly convex. Fix $v\in S^{n-1}$ and write
$$
 K=\{z+rv:z\in K|v^\perp,\ g(z)\le r\le f(z)\}.
$$
In the parallel chord movement \eqref{eq8}, we have
$\beta(z)=-(f(z)+g(z))/2$ and $0\le t\le2$, with $K_0=K$,
$K_1=S_vK$, and $K_2=K^v$. Let $Z$ be the compact convex set in
$\R^{n+1}$ defined by \eqref{EcentroidZ}, so that
$\Gamma_{\mathcal E_0}(K_t)=\pi_{t,v}Z$.

We claim that if $\beta$ is not the restriction to $K|v^\perp$ of a linear functional on $v^\perp$, then $Z$ is a smooth convex body whose surface area measure $S(Z,\cdot)$ has support $S^n$. To prove this, we first show that $h_Z$ is a norm on $\R^{n+1}$. To this end, suppose that $h_Z(w,s)=0$. By \eqref{EcentroidZ}, we have
\begin{equation}\label{1129b}
 w\cdot x+s\beta(x|v^\perp)=0
\end{equation}
for almost all $x\in K$. Since $f$ and $g$ are concave and convex, respectively, they are continuous on $\relint(K|v^\perp)$, and hence so is $\beta=-(f+g)/2$. Therefore the left-hand side of \eqref{1129b} is continuous on $\inte K$, so the equality holds for every $x\in\inte K$. Replacing such an $x$ by $x+rv$ for sufficiently small $|r|$ and subtracting the two equations, we obtain $w\cdot v=0$, so $w\in v^{\perp}$. Since $(\inte K)|v^{\perp}=\relint(K|v^\perp)$, we have $w\cdot z+s\beta(z)=0$, for every $z\in\relint(K|v^\perp)$. If $s\ne0$, then
$\beta(z)=-s^{-1}w\cdot z$ on $\relint(K|v^\perp)$. This identity extends to the boundary, since the concavity and upper semicontinuity of $f$ and the convexity and lower semicontinuity of $g$ ensure that both functions are continuous along
each segment joining a relative-interior point to a boundary point. This contradicts the hypothesis on $\beta$. Therefore $s=0$ and it follows from \eqref{1129b} that $w=o$, since $w\in v^\perp$ and
$\relint(K|v^\perp)\neq\emptyset$.  Consequently, the linear map
$$
 (w,s)\mapsto
 \big(x\mapsto w\cdot x+s\beta(x|v^\perp)\big)
$$
from $\R^{n+1}$ into $L^\infty(K,\mu_K)$ is injective. By \eqref{EcentroidZ}, $h_Z$ is the norm induced by
this map from the norm of $\mathcal E_0(K,\mu_K)$.

In particular, $Z$ is an $o$-symmetric convex body. By the strict convexity hypothesis, $h_Z$ is a strictly convex norm, so its unit ball $Z^\circ$ is strictly convex and hence each of its exposed faces is a singleton. By \cite[Lemma~2.2.3, p.~83]{S}, the normal cone of $Z$ at each boundary point is therefore a ray, so there is a unique supporting hyperplane at each point in $\bd Z$.  Consequently, $Z$ is smooth, implying that the
Gauss map $g_Z:\bd Z\to S^n$ (see Section~\ref{basics}) is continuous. Moreover, $g_Z$ is surjective. Thus for each nonempty open subset $E$ of $S^n$, the set $g_Z^{-1}(E)$ is a nonempty relatively open subset of $\bd Z$ and hence has positive $\mathcal H^n$-measure (as can be seen by radial projection onto $S^n$).
By the definition of surface area measure in Section~\ref{basics}, the support of $S(Z,\cdot)$ is $S^n$. This proves the claim.

Suppose that $\beta$ is not the restriction of a linear functional.
To express the volume of $\Gamma_{\mathcal E_0}(K_t)=\pi_{t,v}Z$ in terms of $S(Z,\cdot)$, let $v_t=e_{n+1}-tv$. Then $\pi_{t,v}Z=\pi_{t,v}(Z|v_t^\perp)$. The restriction of $\pi_{t,v}$ to $v_t^\perp$ fixes the subspace $v^\perp\cap e_{n+1}^\perp$ (here $v$ is identified with $(v,0)$ in $\R^{n+1}$), and maps the unit vector $(v+te_{n+1})/\sqrt{1+t^2}$, orthogonal to this subspace, to $\sqrt{1+t^2}\,v$. Hence its absolute $n$-dimensional Jacobian is
$\sqrt{1+t^2}=\|v_t\|$. By Cauchy's projection formula
\cite[(A.45), p.~408]{Gar06},
\begin{equation}\label{ECauchy}
 V(\Gamma_{\mathcal E_0}(K_t))
 =\|v_t\|\mathcal H^n(Z|v_t^\perp)
 =\frac12\int_{S^n}|\omega\cdot(e_{n+1}-tv)|\,dS(Z,\omega).
\end{equation}
Recall that $K_0=K$, $K_1=S_vK$, and $V(\Gamma_{\mathcal E_0}K_2)
=V(\Gamma_{\mathcal E_0}K_0)$ by \eqref{Ecovariance}. Applying \eqref{ECauchy} with $t=0,1,2$ and using the identity
$$(|a+b|+|a-b|)/2-|a|=\max\{|a|,|b|\}-|a|=\max\{|b|-|a|,0\},$$
we obtain
\begin{eqnarray*}
V(\Gamma_{\mathcal E_0}K)-V(\Gamma_{\mathcal E_0}(S_vK))&=&
 \frac12\left(V(\Gamma_{\mathcal E_0}K_0)
 +V(\Gamma_{\mathcal E_0}K_2)\right)
 -V(\Gamma_{\mathcal E_0}K_1)\\
&=&\frac12\int_{S^n}\max\{|\omega\cdot v|-|\omega\cdot(e_{n+1}-v)|,0\}\,dS(Z,\omega).
\end{eqnarray*}
The nonnegative integrand is positive when $\omega=(v+e_{n+1})/\sqrt2$ and, by continuity, on a nonempty open subset of $S^n$. Since the support of $S(Z,\cdot)$ is $S^n$, the integral is positive. Thus the inequality in \eqref{ESteiner} is strict unless $\beta$ is the restriction of a linear functional on $v^\perp$.

Suppose that equality holds in \eqref{LIBPC}. Applying \eqref{LIBPC} to $S_vK$ and using $V(S_vK)=V(K)$ shows that there is equality in \eqref{ESteiner} for every $v\in S^{n-1}$. Hence $-\beta=(f+g)/2$ is the restriction of a linear functional on $v^\perp$ for each $v$, so the midpoints of the chords of $K$ parallel to $v$ lie in a hyperplane through the origin. By a well-known characterization of ellipsoids (see, for example, \cite[Theorem~9.2.4]{Gar06}), $K$ is an ellipsoid. If $c$ is the center of $K$ and $v$ is a unit vector
parallel to one of its principal axes, then $K$ is symmetric with respect to the hyperplane $\{x\in\R^n:x\cdot v=c\cdot v\}$.
The midpoints of the chords of $K$ parallel to $v$ therefore lie in this hyperplane, so $(f(z)+g(z))/2=c\cdot v$ for every $z\in K|v^\perp$. A linear functional on $v^\perp$ cannot be constant
on a set with nonempty interior in $v^\perp$ unless it is identically zero. Thus $c\cdot v=0$ for each principal direction $v$, and $c=o$. Conversely, every $o$-symmetric ellipsoid is a nonsingular linear image of $B^n$, and equality follows from \eqref{Ecovariance} and the transformation rule for volume.
\end{proof}

\begin{rem}\label{Einterpretations}
{\em (i) We call \eqref{LIBPC} the {\em law-invariant Busemann--Petty centroid inequality}. The additional hypothesis for its equality condition cannot be omitted, because if $\mathcal E_0=L^\infty(0,1)$, then $\Gamma_{\mathcal E_0}K=\conv(K\cup(-K))$ and equality holds for every $o$-symmetric convex body. On the other hand, strict convexity is not necessary, as is shown by the classical case $\mathcal E_0=L^1(0,1)$.

(ii) Under the additional norm hypothesis in Proposition~\ref{LIBPCthm}, the function $t\mapsto V(\Gamma_{\mathcal E_0}(K_t))$ is strictly convex for any parallel chord movement $(K_t)_{t\in I}$ unless $\beta$ agrees $\mathcal H^{n-1}$-almost everywhere on $K|v^\perp$ with a linear functional on $v^\perp$. Indeed, the argument in the proof of Proposition~\ref{LIBPCthm}, using Fubini's theorem in place of the continuity of $\beta$, again shows that the support of $S(Z,\cdot)$ is $S^n$, and strict convexity then follows from
\eqref{ECauchy}, since for $t_1\ne t_2$ the quantities $\omega\cdot v_{t_1}$ and $\omega\cdot v_{t_2}$ have opposite signs on
a nonempty open subset of $S^n$.

(iii) Li and Leng \cite[Theorems~1.1 and~1.2]{LL} extended the shadow system method of Campi and Gronchi to Orlicz centroid bodies,
providing another proof of the Orlicz Busemann--Petty centroid
inequality first established by Lutwak, Yang, and Zhang \cite{LYZ1}.
Nguyen \cite{Ngu} introduced Orlicz--Lorentz centroid bodies and
proved the corresponding centroid inequality. Shadow system and
strict convexity results for these bodies were established by
Chen and Yang \cite[Theorems~1.1 and~3.1]{CY} and Zhang and Fang
\cite[Theorems~3.1 and~3.2]{ZF}.  The Orlicz--Lorentz centroid bodies are obtained in \eqref{EcentroidK} by taking
$\mathcal E_0=\Lambda_{\varphi,\omega}$, equipped with the Luxemburg norm \eqref{Luxemburg}, with the Orlicz centroid bodies associated with even Orlicz functions corresponding to $\omega\equiv1$; compare \cite[(1.2), p.~2]{CY}. As we showed in Section~\ref{Banach}, the additional norm hypothesis in Proposition~\ref{LIBPCthm} is satisfied if $\varphi$ is strictly convex.

(iv) Inequality \eqref{LIBPC} can also be deduced from a stochastic inequality of Paouris and Pivovarov \cite[Theorem~5.1]{PP17}, by extending their argument for Orlicz centroid bodies in Section~5 of that paper. Indeed, let $C_N$ be the convex body in $\R^N$ whose
support function is the norm
$$
 h_{C_N}(a)=
 \left\|\sum_{i=1}^N a_i1_{((i-1)/N,i/N)}
 \right\|_{\mathcal E_0},
$$
where $a=(a_1,\ldots,a_N)$, and let $X_1,X_2,\ldots$ be independent random vectors uniformly distributed on $K$. For $x_1,\ldots,x_N\in\R^n$, write $[x_1,\ldots,x_N]C_N=\{\sum_{i=1}^N a_ix_i: (a_1,\ldots,a_N)\in C_N\}$. The random convex bodies
$[X_1,\ldots,X_N]C_N$ converge almost surely to $\Gamma_{\mathcal E_0}K$ in the Hausdorff metric. By the Glivenko--Cantelli theorem, the corresponding decreasing rearrangements converge uniformly almost surely (cf.\ the proof of Lemma~\ref{Econtinuity}). Applying this observation to a countable dense set of directions and using \eqref{1126a} yields the desired Hausdorff convergence. Applying \cite[Theorem~5.1]{PP17} to these random convex bodies and passing to the limit yields \eqref{LIBPC}, but does not provide its equality
condition.
 \qed}
\end{rem}

\section{The volume of $L^p$-centroid bodies and $L^p$ zonoids}\label{volume}

In this section, we investigate the following two problems mentioned in the introduction.

\begin{prob}\label{prob2}
Let $n\ge 2$. Is it true that for $p\ge 1$, there exists a constant $a_{n,p}$, independent of $K$, such that
\begin{equation}\label{eq19}
V(\Gamma_p(K))^p=\frac{a_{n,p}}{V(K)^n}\int_K\cdots \int_K V([o,x_1,\dots,x_n])^p\,dx_1\cdots dx_n=a_{n,p}\Delta_p(K),
\end{equation}
for every convex body $K$ in $\R^n$, if and only if $p=1$ or $p=2$?  Here $[o,x_1,\dots,x_n]$ denotes the simplex with vertices at $o, x_1,\dots,x_n$.
\end{prob}

\begin{prob}\label{prob1}
Let $n\ge 2$. Is it true that for $p\ge 1$, there exists a constant $b_{n,p}$, independent of $\mu$, such that
\begin{equation}\label{eq25}
V(Z_p(\mu))^p=b_{n,p}\int_{\R^n}\cdots\int_{\R^n}
|\det(x_1,\dots,x_n)|^p
\,d\mu(x_1)\cdots\,d\mu(x_n)=b_{n,p}\Delta_p(\mu),
\end{equation}
for every nondegenerate even Borel probability measure $\mu$ on $\R^n$ with finite $p$th moment, if and only if $p=1$ or $p=2$?
\end{prob}

Recall from the introduction that for a convex body $K$ in $\R^n$ and a nondegenerate even Borel probability measure $\mu$ on $\R^n$ with finite $p$th moment, we define
\begin{equation}\label{eq26}
R_p(K)=\frac{V(\Gamma_pK)^p}{\Delta_p(K)}\quad{\text{and}}\quad R_p(\mu)=\frac{V(Z_p(\mu))^p}{\Delta_p(\mu)}.
\end{equation}
Recall that $\gamma_n$ denotes the standard Gauss measure on $\R^n$ defined by \eqref{eq1121b} and that
$$\nu_n=\frac{1}{2n}\sum_{i=1}^n\left(\delta_{e_i}+\delta_{-e_i}
\right).$$
Then by \eqref{eq28},
$$h_{Z_p(\nu_n)}(u)^p=\frac{1}{n}\sum_{i=1}^n|u_i|^p,\quad u\in S^{n-1},$$
so
$$Z_p(\nu_n)=n^{-1/p}([-e_1,e_1]+_p\cdots+_p[-e_n,e_n])=
n^{-1/p}B^n_{p'},\quad \frac{1}{p}+\frac{1}{p'}=1,$$
where $B^n_{p'}$ is the $l^{p'}$ ball (see \eqref{1121c}). In \cite[Remark~1.10 and Example~1.11]{GJ}, the authors use the latter expression and in our notation define $Q_p$ (in its continuous form) by
$$Q_p=\left(\frac{R_p(\nu_2)}{R_p(\gamma_2)}\right)^{1/p}.$$
They find an explicit formula for $Q_p$ (the case $n=2$ of \eqref{nn1} below) which satisfies $Q_1=Q_2=1$ and $\lim_{p\to \infty}Q_p=2/\pi$, and plot $Q_p$ using Mathematica.  The resulting graph on \cite[p.~20]{GJ} (see also Figure~1 below) indicates that $Q_p>1$ when $1<p<2$ and $Q_p<1$ when $p>2$.  In summary, \cite{GJ} provides strong numerical evidence for an affirmative answer to Problem~\ref{prob1}, which we now confirm.  We first state two lemmas.

\begin{lem}\label{lemnn}
Let $n\ge 2$, $p\ge 1$, and let
$$Q_{n,p}=\left(\frac{R_p(\nu_n)}{R_p(\gamma_n)}\right)^{1/p},$$
so that $Q_{2,p}=Q_p$ from \cite[Example~1.11]{GJ}. Then

\begin{equation}\label{nn1}
Q_{n,p}=\frac{2^n\Gamma(2-1/p)^n}{
\kappa_n\Gamma(n+1-n/p)(n!)^{1/p}}
\left(\frac{\pi^{n/2}\prod_{i=1}^n\Gamma((p+i)/2)}{
\Gamma((p+1)/2)^n\prod_{i=1}^n
\Gamma(i/2)}\right)^{1/p},
\end{equation}
where $\kappa_n=V(B^n)$, and where \eqref{nn1} agrees with the expression for $Q_p$ in \cite[p.~20]{GJ} when $n=2$.
\end{lem}

\begin{proof}
We have
$$V(Z_p(\nu_n))=V(n^{-1/p}B^n_{p'})=n^{-n/p}V(B^n_{p'})
=n^{-n/p}\frac{2^n\Gamma(1+1/p')^n}{\Gamma(1+n/p')}=
\frac{2^n\Gamma(2-1/p)^n}{n^{n/p}\Gamma(n+1-n/p)};$$
the formula for $V(B^n_{p'})$ can be found in \cite[p.~1317]{KV}, for example, where it is ascribed to Dirichlet, but is not hard to prove directly. From the definition of $\Delta_p(\mu)$ in \eqref{eq25}, we find that
$$\Delta_p(\nu_n)=\frac{1}{(2n)^n}\sum_{x_1,\dots,x_n\in\{\pm e_1,\dots,\pm e_n\}}|\det(x_1,\dots,x_n)|^p=\frac{n!}{n^n},$$
since the determinant is nonzero if and only if the vectors $x_1,\dots,x_n$ use all $n$ coordinate axes exactly once, in which case its absolute value is 1.  Therefore
\begin{equation}\label{eq1111}
R_p(\nu_n)^{1/p}=\frac{V(Z_p(\nu_n))}{\Delta_p(\nu_n)^{1/p}}=
\frac{2^n\Gamma(2-1/p)^n}{(n!)^{1/p}\Gamma(n+1-n/p)}.
\end{equation}

By \eqref{eq28} and the rotation invariance of $\gamma_n$, we have
$$h_{Z_p(\gamma_n)}(u)^p=\frac{2}{\sqrt{2\pi}}\int_0^{\infty}
s^pe^{-s^2/2}
\,ds=\frac{2^{p/2}}{\sqrt{\pi}}\,\Gamma\!\left(\frac{p+1}{2}\right),$$
a constant for $u\in S^{n-1}$.  Consequently,
\begin{equation}\label{eqq1}
V(Z_p(\gamma_n))=\kappa_n2^{n/2}\left(\frac{\Gamma((p+1)/2)}{\sqrt{\pi}}
\right)^{n/p}.
\end{equation}
From the definition of $\Delta_p(\mu)$ in \eqref{eq25}, we see that $\Delta_p(\gamma_n)$ is the expectation of $|\det G|^p$, where $G$ is the $n\times n$ random matrix whose columns $X_1,\dots,X_n$ are independent standard Gaussian random vectors in $\R^n$.  Let $R$ be the upper triangular factor in a QR decomposition of $G$, with positive diagonal entries, so that $G^TG=R^TR$. Then the $R_{ii}^2$ are independent, with $R_{ii}^2\sim\chi^2_{n-i+1}$;
see \cite[Theorem~3.2.14]{Mu}.  If $X\sim \chi_i$, then
$${\mathbb{E}}X^p=\frac{1}{2^{(i/2)-1}\Gamma(i/2)}\int_0^{\infty}r^{p+i-1}
e^{-r^2/2}\,dr=2^{p/2}\frac{\Gamma((p+i)/2)}{\Gamma(i/2)}.$$
Thus
$$\Delta_p(\gamma_n)={\mathbb{E}}\prod_{i=1}^n\chi_i^p=
\prod_{i=1}^n{\mathbb{E}}\chi_i^p=2^{np/2}\prod_{i=1}^n
\frac{\Gamma((p+i)/2)}{\Gamma(i/2)}.$$
From this and \eqref{eqq1}, we obtain
\begin{equation}\label{eqq2}
R_p(\gamma_n)^{1/p}=\frac{V(Z_p(\gamma_n))}{\Delta_p(\gamma_n)^{1/p}}=
\kappa_n\left(\frac{\Gamma((p+1)/2)^n\prod_{i=1}^n\Gamma(i/2)}
{\pi^{n/2}\prod_{i=1}^n\Gamma((p+i)/2)}\right)^{1/p}.
\end{equation}
Finally, \eqref{nn1} follows from the definition of $Q_{n,p}$, \eqref{eq1111}, and \eqref{eqq2}.
\end{proof}

\begin{rem}\label{rem1123}
{\em  It is worth noting that $R_p(\mu)$ has the same value for every rotationally invariant Borel probability measure $\mu$ on $\R^n$ with finite positive $p$th radial moment. Indeed, if $X$ has distribution $\mu$, we may write $X=RU$, where $R\geq 0$ and $U$ are independent random variables, with $U$ uniformly distributed on
$S^{n-1}$. Let $m_p=\E R^p$, and put
$$
\alpha_{n,p}=\E|e_1\cdot U|^p,~\quad
\beta_{n,p}=\E|\det(U_1,\ldots,U_n)|^p,
$$
where $U_1,\ldots,U_n$ are independent copies
of $U$. By rotational invariance, $Z_p(\mu)$
is a Euclidean ball of radius
$(m_p\alpha_{n,p})^{1/p}$, so $V(Z_p(\mu))^p=\kappa_n^p m_p^n \alpha_{n,p}^n$. Similarly, using the multilinearity of the determinant, we obtain $\Delta_p(\mu)=m_p^n \beta_{n,p}$. Consequently,
$$
R_p(\mu)=\frac{\kappa_n^p \alpha_{n,p}^n}{\beta_{n,p}},
$$
which is independent of the distribution of $R$. In particular, $R_p(\gamma_n)$ is unchanged if $\gamma_n$ is replaced by normalized Lebesgue measure on $B^n$. Thus the same replacement in Lemma~\ref{lemnn} would not change the function $Q_{n,p}$.}
\qed
\end{rem}

\begin{lem}\label{lemnn2}
Let $n\ge 2$.  We have $Q_{n,p}=1$ when $p=1$ or $p=2$, and $$\lim_{p\to\infty}Q_{n,p}=\frac{2^n}{n!\kappa_n}=\frac{V(B^n_1)}
{V(B^n)}<1.$$
\end{lem}

\begin{proof}
It is not hard to check, using $\kappa_n=\pi^{n/2}/\Gamma(1+n/2)$ and the Legendre duplication formula
$$\Gamma(z)\Gamma(z+1/2)=2^{1-2z}\sqrt{\pi}\,\Gamma(2z)$$
that $Q_{n,1}=Q_{n,2}=1$. For the limit as $p\to\infty$, clearly
$$\lim_{p\to\infty}\frac{2^n\Gamma(2-1/p)^n}{
\kappa_n\Gamma(n+1-n/p)(n!)^{1/p}}=\frac{2^n}{n!\kappa_n},$$
so it remains to show that the limit of the remaining term in \eqref{nn1} is 1.  Denoting this term by $E(p)$, it is clear on taking the log and expanding that
$$\log E(p)=O\left(\frac{\log p}{p}\right)\to 0$$
as $p\to\infty$, so $\lim_{p\to\infty}E(p)=1$, as required.  The inequality in the statement of the lemma is due to the fact that $B^n_1$ is a proper subset of $B^n$.
\end{proof}

\begin{prop}\label{prop11}
The answer to Problem~\ref{prob1} is affirmative.
\end{prop}

\begin{proof}
All derivatives will be with respect to $p$ unless stated otherwise.  We aim to show that $Q_{n,p}'=0$ for at most one value of $p$. Together with the properties of $Q_{n,p}$ from Lemma~\ref{lemnn2}, the only possibility then is that $Q_{n,p}>1$ when $1<p<2$ and $Q_{n,p}<1$ when $p>2$, which will prove the proposition.

Let $L(p)=\log Q_{n,p}$ and note that $Q_{n,p}'=0$ if and only if $L'(p)=0$. In view of \eqref{nn1}, we have
$$L(p)=a_n+U(1/p)+b_n/p+V(p)/p,$$
where $a_n$, $b_n$ are constants independent of $p$, \begin{equation}\label{pp1}
U(r)=n\log\Gamma(2-r)-\log\Gamma(n+1-nr),
\end{equation}
and
\begin{equation}\label{pp2}
V(p)=\sum_{i=1}^n\log\Gamma\left(\frac{p+i}{2}\right)-n\log\Gamma
\left(\frac{p+1}{2}\right).
\end{equation}
Let $f(p)=p^2L'(p)$.  Then $Q_{n,p}'=0$ if and only if $f(p)=0$, so it will suffice to show that $f'(p)<0$ for $p>1$. A simple calculation gives
$$f'(p)=\frac{1}{p^2}U''(1/p)+pV''(p).$$
We use the standard notation $\psi_1(z)=d^2(\log\Gamma(z))/dz^2$ for the trigamma function.  Then by \eqref{pp1} and \eqref{pp2},
$$U''(1/p)=n\psi_1(2-1/p)-n^2\psi_1(n+1-n/p)$$
and
$$V''(p)=\frac{1}{4}\left(\sum_{i=1}^n\psi_1\left(\frac{p+i}{2}\right)
-n\psi_1\left(\frac{p+1}{2}\right)\right).$$
Since $\psi_1$ is strictly decreasing (see, for example, \cite[(6.4.10), p.~260]{AS}), each term in the previous sum is at most $\psi_1((p + 1)/2)$, with strict inequality when $i>1$.  Therefore $V''(p)<0$.

Let $s=1-1/p>0$. We claim that
$$U''(1/p)/n=\psi_1(1+s)-n\psi_1(1+ns)<0,$$
which will complete the proof.  Using the standard formula
$$\psi_1(z)=\int_0^{\infty}\frac{te^{-zt}}{1-e^{-t}}\,dt,$$
we obtain
$$\psi_1(1+s)-n\psi_1(1+ns)=\int_0^{\infty}\frac{te^{-st}}{e^{t}-1}\,dt
-\int_0^{\infty}\frac{te^{-st}}{n(e^{t/n}-1)}\,dt.$$
The strict convexity of $e^t$ implies that $e^t-1>n(e^{t/n}-1)$, and the claim is proved.
\end{proof}

Since \cite[Example~1.11]{GJ} involves measures and not convex bodies, Problem~\ref{prob2} is still left open. To address the latter, for each convex body $K$ in $\R^n$, let $R_p(K)=V(\Gamma_pK)^p/\Delta_p(K)$, as in \eqref{eq26}. A natural approach is to define
\begin{equation*}\label{eq27}
Q(n,p)=\left(\frac{R_p(C^n)}{R_p(B^n)}\right)^{1/p},
\end{equation*}
where $C^n=[-1,1]^n$, with a view to proving that $Q(n,p)<1$ when $p>2$ and $Q(n,p)>1$ when $1<p<2$.

\begin{prop}\label{prop10}
We have $Q(n,p)=1$ when $p=1$ or $p=2$, and \begin{equation}\label{eq:prp10}
\lim_{p\to\infty}Q(n,p)=\frac{2^n}{\kappa_nD_n}<1,
\end{equation}
where $D_n$ is the maximum value of $|\det A|$ for an $n\times n$ matrix $A$ with entries $\pm 1$.
\end{prop}

\begin{proof}
The first statement follows directly from the fact that \eqref{eq19} holds when $p=1$ and $p=2$, as was mentioned above. For the second statement, note that by \eqref{pcentroid}, for $o$-symmetric $K$ we have
$$h_{\Gamma_pK}(u)\to \max_{x\in K}|u\cdot x|=\max_{x\in K}u\cdot x=h_K(u),\quad u\in S^{n-1},$$
so $\Gamma_pK\to K$ as $p\to \infty$.  From \eqref{1121a} and the definition of $\Delta_p(K)$ in \eqref{eq19}, we obtain
$$\Delta_p(K)^{1/p}\to\max_{x_1,\ldots,x_n\in K}
V([o,x_1,\ldots,x_n])=\frac{1}{n!}\max_{x_1,\ldots,x_n\in K}
|\det(x_1,\ldots,x_n)|$$
as $p\to\infty$. Hence
\begin{equation}\label{eq:general}
\lim_{p\to\infty}R_p(K)^{1/p}=\frac{n!\,V(K)}{\displaystyle
 \max_{x_1,\ldots,x_n\in K}|\det(x_1,\ldots,x_n)|}.
\end{equation}
For $K=B^n$, Hadamard's determinant inequality \cite[Theorem~9.66]{Axl} shows that the maximum in \eqref{eq:general} is $1$, attained when $x_1,\ldots,x_n$ form an orthonormal basis.  Hence
\begin{equation}\label{eq:ball}
 \lim_{p\to\infty}R_p(B^n)^{1/p}=n!\kappa_n.
\end{equation}
For $K=C^n$, the determinant is affine in each scalar entry of the
matrix $[x_1,x_2,\dots,x_n]$.  Therefore its absolute value,
being convex in each entry separately, attains its maximum over $x_1,\dots,x_n\in C^n$ when all the entries are $\pm1$.  Thus
\begin{equation}\label{eq:cube}
 \lim_{p\to\infty}R_p(C^n)^{1/p}=n!\,2^n/D_n.
\end{equation}
The limit in \eqref{eq:prp10} follows from \eqref{eq:cube} and \eqref{eq:ball}.

It remains to prove that $\kappa_nD_n>2^n$. A proof of the known bound $D_n\geq\sqrt{n!}$ is given in \cite[Chapter~7, Theorem~2, p.~45]{AZ} and attributed to Szekeres and P.~Tur\'an; it can also be proved using the Cauchy--Binet formula. Let $b_n=\kappa_n\sqrt{n!}/2^n$.  The recurrence
$\kappa_{n+2}=2\pi\kappa_n/(n+2)$ yields
$$
 \frac{b_{n+2}}{b_n}
 =\frac{\pi}{2}\sqrt{\frac{n+1}{n+2}}>1,~\quad n\in \N.
$$
Since $b_1=1$ and $b_2=\pi\sqrt2/4>1$, it follows, by applying
this inequality separately to odd and even indices, that $b_n>1$
for every $n\geq2$.  Consequently
$$
 \kappa_nD_n\geq\kappa_n\sqrt{n!}>2^n,
$$
completing the proof of \eqref{eq:prp10}.
\end{proof}

Determining the value of $D_n$ for all $n$ is the still-unsolved Hadamard determinant problem; see, for example, \cite[pp.~40--45]{AZ}.  The easily calculated value $D_2=2$ and Lemma~\ref{lemnn2} imply that
$$\lim_{p\to\infty}Q(2,p)=2/\pi=\lim_{p\to\infty}Q_{2,p},$$
but the two limits are different when $n>2$.  Figure~1 shows the behavior of the two functions.  A rather involved AI-generated proof, unverified and omitted here, claims that $Q(2,p)<1$ when $p>2$ and $Q(2,p)>1$ when $1<p<2$, which would imply an affirmative answer to Problem~\ref{prob2} when $n=2$.  It establishes the inequalities directly, utilizing polar coordinates, circular convolution, and Chebyshev's integral inequality for the case $p>2$ and the planar support-function area formula, Fourier series, Parseval's identity, and elementary estimates for the Fourier multipliers for the case $1<p<2$; the latter case is more challenging, as Figure~1 indicates. (Figure~1 was produced by numerical evaluation of a formula for $Q(2,p)$ for $p\ge 1$, which unfortunately does not seem to be amenable to analytical treatment.) It would be more elegant to prove that $Q(2,p)$ is unimodal, as suggested by Figure~1.  It seems possible that the function $s\to Q(n,1/s)$ is strictly concave for $0<s<1$, for all $n\ge 2$.  However, we have not been able to prove this, nor indeed find any proof showing that $Q(n,p)$ satisfies the expected inequalities for all $n\ge 2$.

\begin{figure}[htb]\label{fig1}
\begin{center}
\epsfig{file=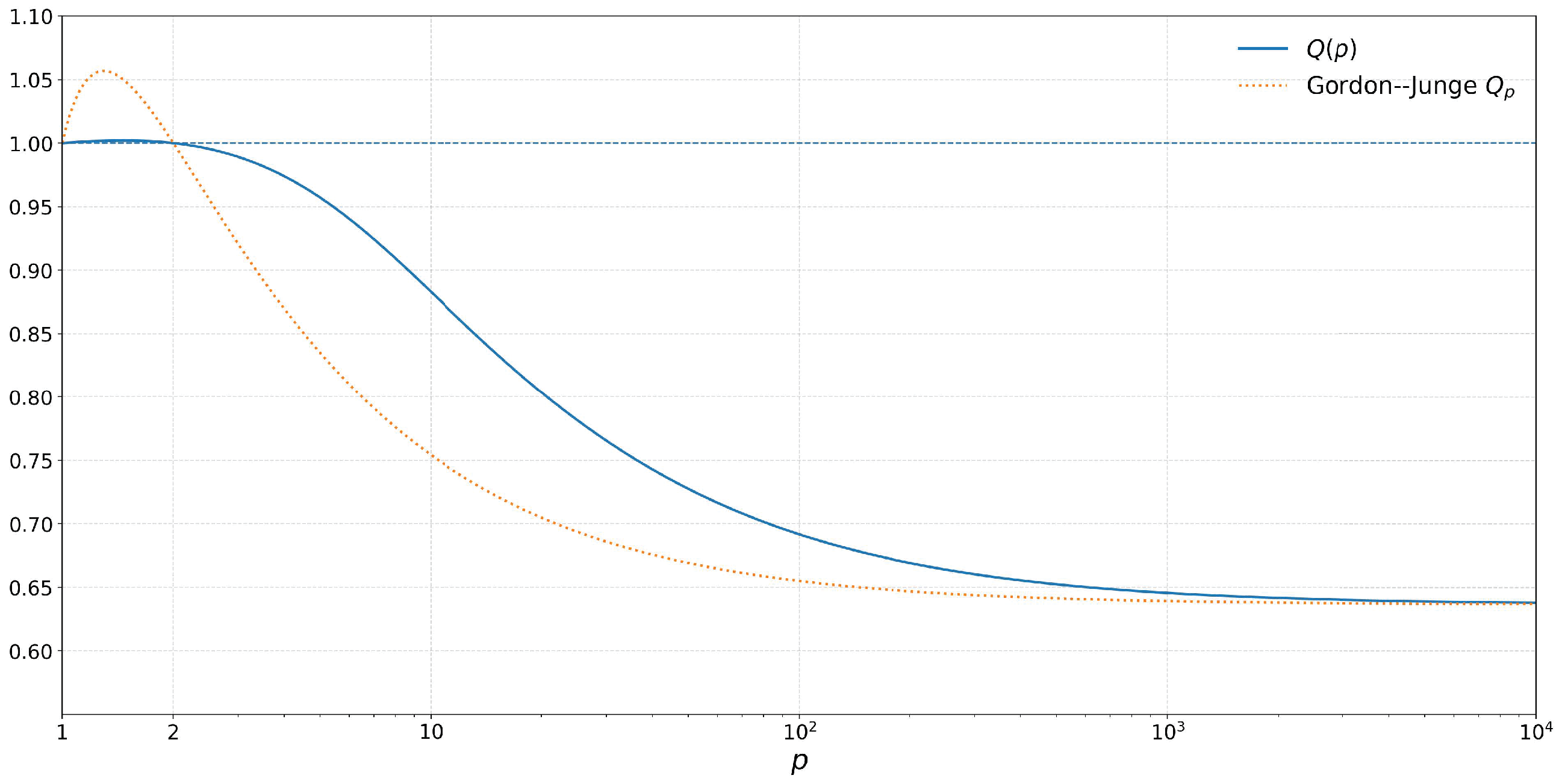, width=13.5cm}
\end{center}
\vspace{0in}
\caption{Graphs of $Q_p=Q_{2,p}$ and $Q(p)=Q(2,p)$, with a logarithmic scale for $p$. The maximum of $Q(p)$ is 1.002052$\dots$. The graph of $Q_p$ agrees with that in \cite[p.~20]{GJ} in the range $1\le p\le 4$ illustrated there.}
\end{figure}

However, a proof becomes available when the cube $C^n$ is replaced by a suitable perturbation of $B^n$.  The following version of it is designed to be accessible to readers less familiar with spherical harmonics.

\begin{prop}\label{prop8}
The answer to Problem~\ref{prob2} is affirmative for all $n\ge 2$.
\end{prop}

\begin{proof}
We shall construct an $o$-symmetric convex body $K_{\ee}$ in $\R^n$ of class $C_+^2$ such that if $Q_{\ee}=R_p(K_\ee)/R_p(B^n)$, where $R_p(K)$ is defined as in \eqref{eq26}, then $Q_{\ee}<1$ for $p>2$ and $Q_{\ee}>1$ for $1<p<2$.  The proof uses a perturbation of the ball and spherical harmonics.

An excellent introduction to spherical harmonics can be found in \cite[Appendix, pp.~623--628]{S}.

A spherical harmonic $f$ of degree $m$ \cite[p.~623]{S} is the restriction to $S^{n-1}$ of a homogeneous polynomial $\bar{f}$ of degree $m$ (or identically zero) on $\R^n$ satisfying $\Delta \bar{f}=0$, where $\Delta$ is the Laplacian on $\R^n$.  It is called zonal if it is invariant under rotation around a fixed axis.  We denote by $\grad_S$, $\Hess_S$, and $\Delta_S$ the spherical gradient, the spherical Hessian (the second covariant derivative), and the spherical Laplacian, respectively; the last is the trace of the Hessian.  Recall that $\Delta_Sf=\dive_S(\nabla_Sf)$. We write
\begin{equation}\label{eq:average}
\av(f)=\frac1{n\kappa_n}\int_{S^{n-1}}f(u)\,du
\end{equation}
for the mean value of $f$ with respect to the normalized spherical measure and note that $\av(1)=1$. The notation suits our purposes better than other more standard ones.  When $f=f(u,v)$, $u,v\in S^{n-1}$, we write
\begin{equation}\label{eq:average2}
(\av_{v}f)(u)=\frac1{n\kappa_n}\int_{S^{n-1}}f(u,v)\,dv.
\end{equation}
Note that when $f(u,v)=f(u\cdot v)$, $(\av_{v}f)(u)$ is independent of $u$, by rotational invariance of spherical measure, and hence a constant.

Let $Y$ be any nonzero spherical harmonic of degree four.  By virtue of its homogeneity and even degree, it is an even function on $S^{n-1}$, and by \cite[(A.2), p.~623]{S}, it satisfies
\begin{equation}\label{eq:eigen}
 -\D Y=4(n+2)Y.
\end{equation}
Integrating \eqref{eq:eigen} over $S^{n-1}$ and using the divergence theorem, we see that $\av(Y)=0$. The product rule
$$\nabla_S\cdot(fX)=(\nabla_Sf)\cdot X+f(\nabla_S\cdot X)$$
with $f=Y$ and $X=\nabla_SY$ yields
$$\dive_S(Y\nabla_SY)=\nabla_S\cdot(Y\nabla_SY)=\|\nabla_SY\|^2+Y\D Y,$$
and integration over $S^{n-1}$, the divergence theorem, and \eqref{eq:eigen} imply that
\begin{equation}\label{eq:gradY}
 \av(\|\grad_S Y\|^2)=-\av(Y\D Y)=4(n+2)\av(Y^2).
\end{equation}

Since $Y$ is even and bounded, we have $1+\ee Y>0$ for sufficiently small $\ee>0$, and can define an $o$-symmetric star body $K_\ee$ in $\R^n$ by
\begin{equation}\label{eq:radial}
 \rho_{K_\ee}(u)=1+\ee Y(u),~\quad u\in S^{n-1}.
\end{equation}
Furthermore, the smoothness of $Y$ implies that as $\ee\to 0+$, $\rho_{K_\ee}$ converges uniformly to 1, while its spherical gradient and Hessian converge uniformly to zero. It follows that for sufficiently small $\ee$, the second fundamental form of the radial hypersurface corresponding to $K_{\ee}$ remains positive definite and hence $K_\ee$ is a convex body of class $C^2_+$.

Our goal is to show that for $p>1$,
\begin{equation}\label{eq:goal}
 \log\frac{R_p(K_\ee)^{1/p}}{R_p(B^n)^{1/p}}
 =-\frac{n(n+4)(p-1)(p-2)(3n+p+4)}
 {2(n+1)(n+p+2)^2}\,\av(Y^2)\,\ee^2
 +O(\ee^3).
\end{equation}
We have $\av(Y^2)>0$ and the factor before it is positive for $1<p<2$ and negative for $p>2$. Thus \eqref{eq:goal} will prove the proposition.

\smallskip

\noindent{{\em Step 1: Calculation of two constants from the Funk--Hecke theorem}}. We shall apply the Funk--Hecke theorem \cite[p.~626]{S}, which says that averaging a spherical harmonic against a function of the scalar product has the effect of multiplying that harmonic by a constant. We calculate the two constants we need, so that knowledge of their usual formulas is not required.  To this end, fix $u\in S^{n-1}$ and put $t=u\cdot v$, $v\in S^{n-1}$. The degree-four zonal harmonic $P_4(t)$, normalized so that $P_4(1)=1$, is explicitly given in \cite[p.~10]{Bou} as
\begin{equation}\label{eq:P4}
 P_4(t)=\frac{(n+2)(n+4)t^4-6(n+2)t^2+3}{(n-1)(n+1)}.
\end{equation}
(Degree four is the lowest for which this proof works. This normalized Gegenbauer polynomial can also be calculated from \cite[(A.8)--(A.10), pp.~625--626]{S}. Using the formula
$$\Delta_Sf(t)=(1-t^2)f''(t)-(n-1)tf'(t)$$
for functions of $t=u\cdot v$, which can be derived from \cite[(3.8), p.~94]{AH}, it is easy to check that \eqref{eq:eigen} does indeed hold with $Y=P_4$.)

Let $F$ be an even continuous function. (This stronger-than-necessary assumption suffices for our purposes.) By the Funk--Hecke theorem, there is a constant $c_F$, independent of the particular spherical harmonic $Y$ of degree four, such that
$$
\av_{v}(F(u\cdot v)Y(v))=c_FY(u)
$$
in the notation of \eqref{eq:average2}. Letting $Y(v)=P_4(u_0\cdot v)$, where $u_0\in S^{n-1}$ is fixed, taking $u=u_0$, and using $P_4(1)=1$, we get
$$
c_F=\av_{v}(F(u_0\cdot v)P_4(u_0\cdot v)).
$$
By rotational invariance this expression is independent of $u_0$. Therefore
\begin{equation}\label{eq:FH}
\av_{v}(F(u\cdot v)Y(v))
 =\av_{v}(F(u\cdot v)P_4(u\cdot v))Y(u).
\end{equation}

We apply \eqref{eq:FH} with $F(t)=|t|^p$ and with
$F(t)=(1-t^2)^{p/2}$.  To calculate the two scalar factors, we let
$t=u\cdot v$ and use the standard spherical integration formula
\begin{equation}\label{eq:sint}
 \av_{v}(g(u\cdot v))=\frac1{n\kappa_n}\int_{S^{n-1}}g(u\cdot v)\,dv=\frac{(n-1)\kappa_{n-1}}{n\kappa_n}
  \int_{-1}^{1}g(t)(1-t^2)^{(n-3)/2}\,dt.
\end{equation}
(The formula, stated in \cite[(1.42), p.~7]{Mul}, is obtained by the substitution $t=u\cdot v$ and Fubini's theorem on hyperplane sections of $S^{n-1}$ orthogonal to $u$.) The substitution $s=t^2$ in the beta function formulas \eqref{eq:beta} gives
\begin{align*}
 &\int_{-1}^1|t|^{p+2j}(1-t^2)^{(n-3)/2}\,dt
   =B\left(\frac{p+2j+1}{2},\frac{n-1}{2}\right),\\
 &\int_{-1}^1t^{2j}(1-t^2)^{(n+p-3)/2}\,dt
   =B\left(j+\frac12,\frac{n+p-1}{2}\right).
\end{align*}
Set $m=n+p$.  Dividing these formulas by their respective cases $j=0$ and using the beta recurrence in \eqref{eq:beta}, with \eqref{eq:sint} we obtain
\begin{align}
 \frac{\av_{v}(|t|^p t^2)}{\av_{v}(|t|^p)}&=\frac{p+1}{m},
 &\frac{\av_{v}(|t|^p t^4)}{\av_{v}(|t|^p)}
 &=\frac{(p+1)(p+3)}{m(m+2)},\label{eq:cosmom}\\
 \frac{\av_{v}((1-t^2)^{p/2}t^2)}{\av_{v}((1-t^2)^{p/2})}
 &=\frac1m,
 &\frac{\av_{v}((1-t^2)^{p/2}t^4)}{\av_{v}((1-t^2)^{p/2})}
 &=\frac3{m(m+2)}.\label{eq:sinmom}
\end{align}
Here all averages are taken in $v$, with $t=u\cdot v$.

Substituting \eqref{eq:P4} in $\av_{v}(|t|^pP_4(t))$ and using the linearity of the integral together with \eqref{eq:cosmom}, we obtain, after some algebra,
\begin{eqnarray}\label{1112a}
\lambda&=&\frac{\av_{v}(|t|^pP_4(t))}{\av_{v}(|t|^p)}\nonumber\\
&=&\frac{(n+2)(n+4)(p+1)(p+3)
       -6(n+2)(p+1)(m+2)+3m(m+2)}
       {(n-1)(n+1)m(m+2)}
=\frac{p(p-2)}{m(m+2)}.
\end{eqnarray}
A similar procedure using \eqref{eq:sinmom} instead gives
\begin{eqnarray}\label{1112b}
\mu&=&\frac{\av_{v}((1-t^2)^{p/2}P_4(t))}
 {\av_{v}{(1-t^2)^{p/2}}}\nonumber\\
 &=&
\frac{3(n+2)(n+4)-6(n+2)(m+2)+3m(m+2)}
 {(n-1)(n+1)m(m+2)}
 =\frac{3p(p-2)}{(n-1)(n+1)m(m+2)}.
\end{eqnarray}
The first equations in these expressions for $\lambda$ and $\mu$, together with \eqref{eq:FH}, yield
\begin{align}
 \frac{\av_{v}(|u\cdot v|^pY(v))}
 {\av_{v}(|u\cdot v|^p)}&=\lambda Y(u),\label{eq:FHcos}\\
 \frac{\av_{v}((1-(u\cdot v)^2)^{p/2}Y(v))}
 {\av_{v}((1-(u\cdot v)^2)^{p/2})}&=\mu Y(u),
 \label{eq:FHsin}
\end{align}
where $\lambda$ and $\mu$ are as above.

\smallskip

\noindent{{\em Step 2: Expansion of $h_{\Gamma_pK_\ee}/h_{\Gamma_pB^n}$}}. We next focus on the expansion of the support function of $\Gamma_pK_{\ee}$.  By \eqref{eq:radial} and \eqref{eq:average},
\begin{equation}\label{eq:118}
 V(K_\ee)=\frac1n\int_{\sph}(1+\ee Y(v))^n\,dv
 =\kappa_n\,\av{(1+\ee Y)^n}.
\end{equation}
Using $\av(Y)=0$ and expanding the binomial gives
\begin{equation}\label{eq:VolK}
 \frac{V(K_\ee)}{\kappa_n}
 =1+\frac{n(n-1)}2\av(Y^2)\ee^2+O(\ee^3).
\end{equation}
(When $n=2$, the last term is zero.) Recall the notation in \eqref{eq:average2} and that $m=n+p$. For $u\in\sph$,
\begin{align*}
 \int_{K_\ee}|u\cdot x|^p\,dx
 =\int_{\sph}|u\cdot v|^p
    \int_0^{1+\ee Y(v)}r^{n+p-1}\,dr\,dv
 =\frac{n\kappa_n}{m}
    \av_{v}(|u\cdot v|^p(1+\ee Y(v))^m).
\end{align*}
Since for $\ee=0$ the last expression is
$(n\kappa_n/m)\av_{v}(|u\cdot v|^p)$, using \eqref{pcentroid} and \eqref{eq:118} we obtain
\begin{equation}\label{eq:supportexact}
 \frac{h_{\Gamma_pK_\ee}(u)^p}{h_{\Gamma_pB^n}(u)^p}
 =\frac{\av_{v}(|u\cdot v|^p(1+\ee Y(v))^m)}
 {\av_{v}(|u\cdot v|^p)\,
  \av{(1+\ee Y)^n}}.
\end{equation}
Note that since $\Gamma_pB^n$ is an $o$-symmetric ball, we have
\begin{equation*}\label{eq:supB}
h_{\Gamma_pB^n}(u)=\left(\frac{V(\Gamma_pB^n)}{\kappa_n}\right)^{1/n},~
\quad u\in S^{n-1}.
\end{equation*}

We expand the right-hand side of \eqref{eq:supportexact}.  Firstly, using the ordinary Taylor formula for $(1+z)^m$ (recall that $m=n+p$ need not be an integer), we obtain
\begin{align*}
 \frac{\av_{v}(|u\cdot v|^p(1+\ee Y(v))^m)}
 {\av_{v}(|u\cdot v|^p)}
 ={}&1+m\frac{\av_{v}(|u\cdot v|^pY(v))}
 {\av_{v}(|u\cdot v|^p)}\,\ee\\
 &+\frac{m(m-1)}2
 \frac{\av_{v}(|u\cdot v|^pY(v)^2)}
 {\av_{v}(|u\cdot v|^p)}\,\ee^2+O(\ee^3).
\end{align*}
By \eqref{eq:FHcos}, the first quotient on the right-hand side is $\lambda Y(u)$. The remaining factor in the right-hand side of \eqref{eq:supportexact} is
\begin{equation}\label{1113b}
 \av((1+\ee Y)^n)^{-1}
 =1-\frac{n(n-1)}2\av(Y^2)\,\ee^2+O(\ee^3),
\end{equation}
where we used \eqref{eq:118}, \eqref{eq:VolK}, and $(1+x)^{-1}=1-x+O(x^2)$. In view of \eqref{eq:supportexact}, multiplying the two expansions yields
\begin{align}
 \frac{h_{\Gamma_pK_\ee}(u)^p}{h_{\Gamma_pB^n}(u)^p}
 ={}&1+m\lambda Y(u)\ee \notag\\
 &+\left(
 \frac{m(m-1)}2
 \frac{\av_{v}(|u\cdot v|^pY(v)^2)}
 {\av_{v}(|u\cdot v|^p)}
 -\frac{n(n-1)}2\av(Y^2)\right)\ee^2
 +O(\ee^3).\label{eq:supportpower}
\end{align}

We will apply a formula involving two spherical derivatives of the
support function, so it is important that the preceding remainder is
controlled in $C^2$, not just pointwise. This follows without
differentiating the nonsmooth factor $|u\cdot v|^p$. To see this, fix $u_0\in S^{n-1}$. For $u$ in a sufficiently small neighborhood of $u_0$, we may choose rotations $T_u$ depending smoothly on $u$, with $T_ue_1=u$. Such a choice can be made by applying Gram--Schmidt orthonormalization to $u$ and $n-1$ fixed vectors that, together with $u_0$, form an orthonormal basis. Since $T_u$ preserves spherical measure, the substitution $v=T_uw$ in the following expression changes the variable of integration from $v$ to $w$:
$$
 \av_{v}(|u\cdot v|^p(1+\ee Y(v))^m)
 =\av_{w}(|e_1\cdot w|^p(1+\ee Y(T_uw))^m).
$$
All derivatives with respect to the local coordinates of $u$ now act
on $Y(T_u w)$, which is smooth and has bounded derivatives, while
the fixed factor $|e_1\cdot w|^p$ is integrable. Differentiation
under the integral is therefore justified up to order two (indeed, to any fixed order). Taylor's formula in $\ee$ has a remainder $O(\ee^3)$ in $C^2$ on each coordinate neighborhood. A finite cover of the sphere gives the claimed uniform $C^2$ remainder.

Now write
\begin{equation}\label{eq:a-b-def}
 \frac{h_{\Gamma_pK_\ee}(u)}{h_{\Gamma_pB^n}(u)}
 =1+a(u)\,\ee+ b(u)\,\ee^2+O(\ee^3),
\end{equation}
with the remainder understood in $C^2$. Taylor's formula for $(1+x)^{1/p}$ with $x=A\ee+B\ee^2$ gives
$$
 (1+A\ee+B\ee^2)^{1/p}
 =1+\frac Ap\ee
 +\left(\frac Bp-\frac{p-1}{2p^2}A^2\right)\ee^2
 +O(\ee^3).
$$
Taking $(1/p)$th powers in \eqref{eq:supportpower}, we find that
\begin{eqnarray}
 a(u)&=&\frac{m\lambda}{p}Y(u),\label{eq:a}\\
 b(u)&=&\frac{m(m-1)}{2p}\frac{\av_{v}(|u\cdot v|^pY(v)^2)}
 {\av_{v}(|u\cdot v|^p)}
 -\frac{n(n-1)}{2p}\av(Y^2)
 -\frac{(p-1)m^2\lambda^2}{2p^2}Y(u)^2.\label{eq:b}
\end{eqnarray}
In particular, $\av(a)=0$ because $\av(Y)=0$. The first expression on the right of \eqref{eq:b} has a particularly
simple average over $u$. Indeed, rotational invariance implies that
$\av_{v}(|u\cdot v|^p)$ is a constant, independent of $u$. Fubini's theorem, followed by rotational invariance once more, gives
\begin{align*}
\av_{u}
\left(
\frac{\av_{v}(|u\cdot v|^pY(v)^2)}
 {\av_{v}(|u\cdot v|^p)}\right)
 =\frac1{\av_{v}(|u\cdot v|^p)}
   \av_{v}(Y(v)^2\av_{u}(|u\cdot v|^p))
 =\av(Y^2).
\end{align*}
Averaging \eqref{eq:b}, and using $m(m-1)-n(n-1)=p(2n+p-1)$, we obtain
\begin{equation}\label{eq:meanb}
 \av(b)=\frac12\left(2n+p-1
 -\frac{(p-1)m^2\lambda^2}{p^2}\right)\av(Y^2).
\end{equation}

\smallskip

\noindent{{\em Step 3: Expansion of $\log(V(\Gamma_pK_\ee)/V(\Gamma_pB^n))$}.}  Let $L$ be a convex body in $\R^n$ of class $C_+^2$ with support function $h_L$.  Then, as in \cite[Lemma~2.3 and p.~5401]{SvH},
\begin{equation}\label{eq:supportvolume}
 V(L)=\frac1n\int_{\sph}h_L(u)
    \det(\Hess_S h_L(u)+h_L(u)I)\,du.
\end{equation}
We shall apply \eqref{eq:supportvolume} and the following calculations to the case when $L=\Gamma_pK_{\ee}$.  (Note that the $L^p$-centroid body of any convex body containing the origin in its interior is of class $C_+^2$; see \cite[pp.~1539--1541]{Pet} for $p=1$ and \cite[p.~123]{LYZ2} for $p>1$.) To this end, suppose that $h_L(u)=r(1+ a(u)\ee+b(u)\ee^2+O(\ee^3))$, with $r>0$ fixed and the
remainder controlled in $C^2$. Put $A=\Hess_S a+aI$ and $B=\Hess_S b+bI$.  The matrix inside the determinant in \eqref{eq:supportvolume}
is $r(I+A\ee +B\ee^2+O(\ee^3))$. The elementary determinant expansion
\begin{equation*}\label{eq:detexp-matrix}
 \det(I+ A\ee+B\ee^2)
 =1+\tr(A)\ee+
 \left(\tr(B)+
 \frac{\tr(A)^2-\tr(A^2)}2\right)\ee^2+O(\ee^3)
\end{equation*}
follows from Taylor's theorem applied to \(f(\varepsilon)=\det(I+\varepsilon A+\varepsilon^2B)\). Indeed, from the standard formulas for the first and second derivatives of a determinant \cite[(46) and (48), p.~8]{PP}, we get
$$
f(0)=1,~\quad f'(0)=\tr(A),~\quad
f''(0)=2\,\tr(B)+\tr(A)^2-\tr(A^2).
$$
Multiplication by $1+a\,\ee+b\,\ee^2$ therefore gives
\begin{align}\label{11113}
 &\frac{h_L\det(\Hess_S h_L+h_LI)}{r^n}\nonumber\\
 &\quad=1+(a+\tr(A))\,\ee
 +\left(b+\tr(B)+a\,\tr(A)
 +\frac{\tr(A)^2-\tr(A^2)}2\right)\ee^2+O(\ee^3).
\end{align}
Recall that $\tr (\nabla_{S}^2a)=\Delta_S a$. Using the symmetry of the Hessian, we obtain
$$
 \tr((\nabla_{S}^2a)^2)=\sum_{i=1}^{n-1}((\nabla_{S}^2a)^2)_{ii}
 =\sum_{i=1}^{n-1}\sum_{j=1}^{n-1}(\nabla_{S}^2a)_{ij}(\nabla_{S}^2a)_{ji}
 =\sum_{i,j=1}^{n-1}((\nabla_{S}^2a)_{ij})^2
 =\|\nabla_{S}^2a\|_{HS}^2,
$$
where the last norm is the Hilbert--Schmidt norm. Therefore
$$
 \tr A=\Delta_S a+(n-1)a,
 ~\quad\tr(A^2)=\|\Hess_S a\|_{HS}^2+2a\Delta_S a+(n-1)a^2.
$$
Consequently,
\begin{align}\label{eq:quadratic}
a\,\tr A+\frac{(\tr A)^2-\tr(A^2)}2
=\frac{(\Delta_S a)^2-\|\Hess_S a\|_{HS}^2}{2}
 +(n-1)a\,\Delta_S a+\frac{n(n-1)}2 a^2.
 \end{align}
To integrate the first term on the right-hand side of \eqref{eq:quadratic}, we assume initially that $n\ge 3$ and use the integrated Bochner formula in \cite[(6.1), p.~5400]{SvH}. With $M=S^{n-1}$ and $f=a$, noting that since $S^{n-1}$ has constant sectional curvature one, $\operatorname{Ric}_{S^{n-1}}(\nabla_{S}a, \nabla_{S}a)=(n-2)|\nabla_{S}a|^2$, and substituting $\tr (\nabla_{S}^2a)=\Delta_S a$ and $\tr((\nabla_{S}^2a)^2)=\|\nabla_{S}^2a\|_{HS}^2$, the formula becomes
\begin{equation*}\label{Bochner}
\int_{S^{n-1}}(\Delta_S a)^2\,du
=(n-1)\int_{S^{n-1}}\|\nabla_{S}a\|^2\,du
+\frac{1}{n-2}\int_{S^{n-1}}\left((n-1)\|\nabla_{S}^2a\|_{HS}^2
-(\Delta_Sa)^2\right)\,du.
\end{equation*}
Using our notation from \eqref{eq:average} and rearranging, we get
\begin{equation} \label{eq:119}
 \av((\Delta_S a)^2-\|\nabla_{S}^2a\|_{HS}^2)
 =(n-2)\av(\|\nabla_{S}a\|^2).
\end{equation}
For $n=2$, both sides of \eqref{eq:119} vanish, since on $S^1$ the covariant Hessian is the $1\times 1$ matrix whose entry is $\Delta_S a$. Also, integration by parts on $S^{n-1}$ gives
$$
 \av(a\Delta_S a)=-\av(\|\nabla_{S}a\|^2).
$$
From this, \eqref{eq:quadratic}, and \eqref{eq:119}, we obtain
\begin{align}\label{11112}
\av\left(
a\,\tr(A)+
\frac{\tr(A)^2-\tr(A^2)}{2}
\right)
=\frac n2\left(
(n-1)\av(a^2)
-\av(\|\nabla_{S}a\|^2)
\right).
\end{align}
Since $\tr(A)=\Delta_S a+(n-1)a$, $\tr(B)=\Delta_S b+(n-1)b$ and the integral of a spherical Laplacian is zero by the divergence theorem, we have
\begin{equation}\label{fin1110}
\av(a+\tr(A))=n\av(a),~\quad  \av(b+\tr(B))=n\av(b).
\end{equation}
From \eqref{eq:supportvolume}, \eqref{11113}, \eqref{11112}, and \eqref{fin1110}, it follows that
\begin{equation}\label{1111}
V(L)/(\kappa_n r^n)=1+n\av(a)\,\ee +\left(n\av(b)+\frac n2
\left((n-1)\av(a^2)
-\av(\|\nabla_{S}a\|^2)
\right)\right)\ee^2+O(\ee^3).
\end{equation}

In view of \eqref{eq:a-b-def}, $h_{\Gamma_pK_\ee}$ has the same form as $h_L$ if we set $r=h_{\Gamma_pB^n}$, so we may apply \eqref{1111} with $L=\Gamma_pK_\ee$ for sufficiently small $\ee$. Equation \eqref{eq:a}, $\av(Y)=0$, and \eqref{eq:gradY} give
$$
 \av(a)=0,~\quad
\av(a^2)=\frac{m^2\lambda^2}{p^2}\av(Y^2),
 ~\quad
 \av(\|\grad_S a\|^2)
 =\frac{4(n+2)m^2\lambda^2}{p^2}\av(Y^2).
$$
Using \eqref{eq:meanb} and substituting these three quantities into
\eqref{1111}, the coefficient of $\ee^2$ becomes
\begin{align*}
 C=\frac n2\left(2n+p-1+
 \frac{m^2\lambda^2}{p^2}
 \left(n-p-4(n+2)\right)\right)\av(Y^2).
\end{align*}
Thus
$$\frac{V(\Gamma_pK_\ee)}{V(\Gamma_pB^n)}=1+C\ee^2+O(\ee^3).$$
Now the Taylor expansion $\log(1+x)=x+O(x^2)$ yields
\begin{equation}\label{eq:centroidvariation}
 \log\frac{V(\Gamma_pK_\ee)}{V(\Gamma_pB^n)}
 =\frac n2\left(2n+p-1+
 \frac{m^2\lambda^2}{p^2}
 \left(n-p-4(n+2)\right)\right)\av(Y^2)\,\ee^2+O(\ee^3).
\end{equation}

\smallskip

\noindent{{\em{Step 4: Expansion of $\log(\Delta_p(K_\ee)/\Delta_p(B^n))$ and conclusion of the proof}}.} We next calculate $\Delta_p(K_\ee)/\Delta_p(B^n)$ in polar coordinates $x_i=r_iv_i$, $v_i\in S^{n-1}$, $i=1,\dots,n$, keeping careful track of the factors that arise from normalization by volume.  Recalling \eqref{eq19} and $\rho_{K_{\ee}}=1+\ee Y$, the numerator is
\begin{eqnarray*}
\Delta_p(K_\ee)&=&\frac{1}{(n!)^pV(K_\ee)^n}\int_{K_\ee}\cdots \int_{K_\ee} |\det(x_1,\dots,x_n)|^p\,dx_1\cdots dx_n\\
&=&\frac{1}{(n!)^pV(K_\ee)^n}
\int_{(S^{n-1})^n}|\det(v_1,\dots,v_n)|^p\prod_{i=1}^n\left(
\int_0^{\rho_{K_{\ee}}(v_i)}r_i^{n+p-1}\,dr_i\right)\,dv_1\cdots dv_n\\
&=&\frac{1}{(n!)^p(n+p)^nV(K_\ee)^n}
\int_{(S^{n-1})^n} |\det(v_1,\dots,v_n)|^p\prod_{i=1}^n
(1+\ee Y(v_i))^{n+p}\,dv_1\cdots dv_n.
\end{eqnarray*}
Making a similar calculation for $\Delta_p(B^n)$ and noting that
$V(K_\ee)/V(B^n)=\av((1+\ee Y)^n)$, we obtain
\begin{equation}\label{eq:detexact}
\frac{\Delta_p(K_\ee)}{\Delta_p(B^n)}
=\frac{
 \displaystyle \av_{v_1,\ldots,v_n}\left(|\det(v_1,\ldots,v_n)|^p
 \prod_{i=1}^n(1+\ee Y(v_i))^m\right)}
 {\displaystyle\av_{v_1,\ldots,v_n}(|\det(v_1,\ldots,v_n)|^p)
 \;\av((1+\ee Y)^n)^{n}},
\end{equation}
where $\av_{v_1,\ldots,v_n}$ denotes the mean value with respect to the normalized product spherical measure on $(S^{n-1})^n$ and where we used our earlier notation $m=n+p$.

We expand the numerator in \eqref{eq:detexact}. Put
$Y_i=Y(v_i)$ temporarily. Since
$$(1+\ee Y_i)^m
 =1+m Y_i\,\ee+\frac{m(m-1)}2Y_i^2\,\ee^2+O(\ee^3),
$$
multiplication of the $n$ factors gives
\begin{equation}\label{eq:prodexpand}
 \prod_{i=1}^n(1+\ee Y_i)^m
 =1+m\left(\sum_{i=1}^nY_i\right)\ee
 +\left(\frac{m(m-1)}2\sum_{i=1}^nY_i^2
 +m^2\sum_{1\le i<j\le n}Y_iY_j\right)\ee^2
 +O(\ee^3).
\end{equation}

For fixed $i$, define
$$
F_i(w)=\av_{\{v_j:j\ne i\}}(|\det(v_1,\ldots,v_{i-1},w,
                  v_{i+1},\ldots,v_n)|^p), ~\quad w\in S^{n-1}.
$$
If $T\in SO(n)$, substitute $v_j=Tu_j$ for $j\ne i$. Rotation invariance of normalized spherical measure and
$|\det(Tu_1,\ldots,Tu_n)|=|\det(u_1,\ldots,u_n)|$ give $F_i(Tw)=F_i(w)$.  As $SO(n)$ acts transitively on
$S^{n-1}$, $F_i$ is constant, say $F_i(w)=D$.  Then
\begin{align*}
D
&=\frac{1}{n\kappa_n}\int_{S^{n-1}}F_i(w)\,dw\\
&=\frac{1}{(n\kappa_n)^n}\int_{S^{n-1}}\!\left(\int_{(S^{n-1})^{n-1}}
  |\det(v_1,\ldots,v_{i-1},w,v_{i+1},\ldots,v_n)|^p
  \prod_{j\ne i}dv_j\right)dw\\
&=\frac{1}{(n\kappa_n)^n}\int_{(S^{n-1})^n}|\det(v_1,\ldots,v_n)|^p
  \prod_{j=1}^n dv_j=\av_{v_1,\ldots,v_n}(|\det(v_1,\ldots,v_n)|^p)>0,
\end{align*}
where the third equality uses Fubini's theorem with $w=v_i$.
Consequently, for $k=1,2$, another application of Fubini's theorem yields
$$
 \av_{v_1,\ldots,v_n}(|\det(v_1,\ldots,v_n)|^pY_i^k)
 =\av_{v_i}(F_i(v_i)Y(v_i)^k)=D\,\av(Y^k).
$$
Hence
$$
 \frac{\av_{v_1,\ldots,v_n}(|\det(v_1,\ldots,v_n)|^pY_i)}
 {\av_{v_1,\ldots,v_n}(|\det(v_1,\ldots,v_n)|^p)}
 =\av(Y)=0,
 \qquad
 \frac{\av_{v_1,\ldots,v_n}(|\det(v_1,\ldots,v_n)|^pY_i^2)}
 {\av_{v_1,\ldots,v_n}(|\det(v_1,\ldots,v_n)|^p)}
 =\av(Y^2).
$$
Thus the linear terms vanish, and the diagonal quadratic terms in \eqref{eq:prodexpand}, after division by the first factor in the denominator of \eqref{eq:detexact}, contribute
\begin{equation}\label{eq:diag}
 \frac{nm(m-1)}2\av(Y^2).
\end{equation}

For the terms $Y_iY_j$ with $i\ne j$, symmetry reduces the calculation to $Y_1Y_2$.  For linearly independent $v_1,v_2$,
let $E=\operatorname{span}\{v_1,v_2\}^{\perp}$. In an orthonormal basis whose first two vectors span $E^{\perp}$, the matrix $(v_1,\ldots,v_n)$ is block upper triangular, with a $2\times2$ block of determinant of absolute value $\sqrt{1-(v_1\cdot v_2)^2}$ and an $(n-2)\times(n-2)$ block with columns $v_3|E,\ldots,v_n|E$.  Expanding the determinant, we obtain
\begin{equation*}\label{eq:factor}
 |\det(v_1,\ldots,v_n)|
 =\left(1-(v_1\cdot v_2)^2\right)^{1/2}
 |\det(v_3|E,\ldots,v_n|E)|,
\end{equation*}
where for $n=2$, the previous determinant is the empty determinant, taken to be $1$.  Hence, using the rotational invariance of the distribution of the projected vectors, we find that
\begin{equation}\label{eq:pairkernel}
 \av_{v_3,\ldots,v_n}(|\det(v_1,\ldots,v_n)|^p)
 =d_{n,p}\left(1-(v_1\cdot v_2)^2\right)^{p/2},
\end{equation}
for some constant $d_{n,p}>0$ with $d_{2,p}=1$ independent of $v_1,v_2$. The identity holds for almost all $(v_1,v_2)$, which suffices for the integrals.

Recall that $Y_1=Y(v_1)$ and $Y_2=Y(v_2)$. By \eqref{eq:FHsin} with $u=v_1$ and $v=v_2$, for each $v_1$, we have
\begin{equation}\label{1113a}
 \av_{v_2}(\left(1-(v_1\cdot v_2)^2\right)^{p/2}Y_2)
 =\mu Y_1
 \av_{v_2}(\left(1-(v_1\cdot v_2)^2\right)^{p/2}).
\end{equation}
By rotational invariance of normalized spherical measure, the average on the right-hand side of \eqref{1113a} is independent of $v_1$, since any two choices of $v_1$ are related by a rotation. Since $Y_1$ and $Y_2$ are independent of $v_3,\dots,v_n$, it follows by \eqref{eq:pairkernel} and \eqref{1113a} that
\begin{eqnarray*}
\frac{\av_{v_1,\ldots,v_n}(|\det(v_1,\ldots,v_n)|^pY_1Y_2)}
 {\av_{v_1,\ldots,v_n}(|\det(v_1,\ldots,v_n)|^p)}
 &=&\frac{\av_{v_1,v_2}(\left(1-(v_1\cdot v_2)^2\right)^{p/2}Y_1Y_2)}
 {\av_{v_1,v_2}(\left(1-(v_1\cdot v_2)^2\right)^{p/2})}\\
 &=&\frac{\av_{v_1}\left(Y_1
 \av_{v_2}
 \left((1-(v_1\cdot v_2)^2)^{p/2}Y_2\right)
 \right)}
 {\av_{v_1,v_2}(\left(1-(v_1\cdot v_2)^2\right)^{p/2})}
 =\mu\av(Y^2),
\end{eqnarray*}
There are $\binom n2$ such pairs in \eqref{eq:prodexpand}, each with coefficient $m^2$.  Their total contribution to \eqref{eq:detexact} is therefore
\begin{equation}\label{eq:pairs}
 \frac{n(n-1)m^2\mu}{2}\av(Y^2).
\end{equation}

By \eqref{eq:diag} and \eqref{eq:pairs}, we conclude that apart from the factor $\av((1+\ee Y)^n)^{n}$, the expansion of \eqref{eq:detexact} is
$$
 1+\frac12\left(nm(m-1)+n(n-1)m^2\mu\right)
 \av(Y^2)\,\ee^2+O(\ee^3).
$$
It remains to divide by the just-mentioned factor. By \eqref{1113b},
$$
 \av((1+\ee Y)^n)^{-n}
 =1-\frac{n^2(n-1)}2\av(Y^2)\,\ee^2+O(\ee^3).
$$
The product of the last two expansions is
\begin{eqnarray*}\label{eq:detratio}
 \frac{\Delta_p(K_\ee)}{\Delta_p(B^n)}
 &=&1+\frac12\left(nm(m-1)+n(n-1)m^2\mu
 -n^2(n-1)\right)\av(Y^2)\,\ee^2+O(\ee^3)\nonumber\\
 &=&1+\frac n2\left(p(2n+p-1)+(n-1)m^2\mu\right)\av(Y^2)\,\ee^2+O(\ee^3).
\end{eqnarray*}
Now the Taylor expansion $\log(1+x)=x+O(x^2)$ gives
\begin{equation}\label{eq:detvariation}
 \log\frac{\Delta_p(K_\ee)}{\Delta_p(B^n)}
 =\frac n2\left(p(2n+p-1)+(n-1)m^2\mu\right)\,\av(Y^2)\ee^2+O(\ee^3).
\end{equation}
From \eqref{eq:centroidvariation}, \eqref{eq:detvariation}, and the definition of $R_p$ in \eqref{eq26}, after some algebraic simplification we obtain
\begin{eqnarray}\label{eq:pre-final}
\log\frac{R_p(K_\ee)^{1/p}}{R_p(B^n)^{1/p}}&=&
\log\frac{V(\Gamma_pK_\ee)}{V(\Gamma_pB^n)}-\frac{1}{p}
\log\frac{\Delta_p(K_\ee)}{\Delta_p(B^n)}\nonumber\\
&=&\frac{nm^2}{2p^2}
 \left((n-p-4(n+2))\lambda^2-p(n-1)\mu\right)\av(Y^2)\,\ee^2+O(\ee^3).
\end{eqnarray}
On substituting $m=n+p$ and the values of $\lambda$ and $\mu$ from \eqref{1112a} and \eqref{1112b} into
\eqref{eq:pre-final}, and performing the necessary rather tedious algebra, we finally arrive at \eqref{eq:goal}.  This completes the proof.
\end{proof}

\medskip
\noindent{\bf Declaration of competing interest.}
The author has no competing interests to declare.

\medskip
\noindent{\bf Funding.}
This research received no specific funding.

\medskip
\noindent{\bf Declaration of generative AI and AI-assisted technologies in the manuscript preparation process.}
During the preparation of this work, the author used OpenAI's ChatGPT Plus extensively to assist in mathematical investigations, including the development of proofs, as well as in literature searches and proofreading. After using this tool, the author reviewed, verified, and edited the content and takes full responsibility for the content of the published article.

\end{document}